\documentclass[11pt,letterpaper]{article}
\usepackage[T1]{fontenc}
\usepackage{lmodern}
\usepackage[margin=1in]{geometry}
\usepackage{microtype}
\usepackage{amsmath,amssymb,amsthm}
\usepackage{tikz}
\usepackage{hyperref}
\definecolor{inkblue}{RGB}{15,66,110}
\hypersetup{colorlinks=true,allcolors=inkblue,bookmarksnumbered=true,
  pdfauthor={Michael Spece}}
\newtheorem{theorem}{Theorem}
\newtheorem{lemma}[theorem]{Lemma}
\newtheorem{corollary}[theorem]{Corollary}

\newcommand{\Z}{\mathbb Z}
\newcommand{\R}{\mathbb R}
\newcommand{\E}{\mathbb E}
\newcommand{\Prob}{\mathbb P}
\DeclareMathOperator{\Var}{Var}
\newenvironment{cdpicture}{\begin{figure}[!htbp]\centering}{\end{figure}}
\newcommand{\cdCaption}[1]{\caption{#1}}
\newcommand{\cdsection}[1]{\section{#1}}
\newcommand{\cdsubsection}[1]{\subsection{#1}}
\hypersetup{pdftitle={On the Equivalence of Uniform Curvature and Usefulness in Planar First-Passage Percolation}}
\title{On the Equivalence of Uniform Curvature\\
and Usefulness in Planar First-Passage Percolation}
\author{Michael Spece}
\date{28 December 2026}

\begin{document}
\makeatletter
\begin{center}
\setlength{\parskip}{0pt}
{\LARGE\@title\par}
\medskip
{\large\@author\par}
\@date
\end{center}
\makeatother

\begin{abstract}
On the square lattice we prove that uniform curvature of the limit
shape requires a useful edge law.
For laws with a finite exponential moment, Theorem A of the
unrefereed draft ``Fluctuations and curvature in planar first-passage
percolation'' would give the converse.

For independent edge times with a common law of finite mean and
positive minimum, usefulness means that the mass at the minimum
lies strictly below the oriented bond percolation threshold.
Above the threshold a flat edge rules out uniform curvature.
Scale the minimum to one. At the threshold the limit shape touches
the unit diamond at a single point in each quadrant.
We prove that the normal gap \(h(s)\) at tangential distance \(s\)
from that point is \(O(s^{2+\delta})\) for a universal \(\delta>0\).
This bound rules out positive curvature even at an isolated contact.

The proof compares the cost of tilting a path with the spread of
critical oriented percolation from a half-line. For the variance
\(v_n\) of the right edge we prove
\(v_n/v_m\ge c(n/m)^{1+\varepsilon}\) for some \(\varepsilon>0\)
and all sufficiently large \(n\ge m\).
For laws with a gap above one, convergence of \(\log v_n/\log n\)
to \(\alpha\) is equivalent to convergence of \(\log h(s)/\log s\)
to \(2/(2-\alpha)\).

When the support accumulates at one, small positive excess costs
can change the order of contact. We construct laws on \([1,2]\)
with a smooth positive density on \((1,2)\) for which
\(\log h(s)/\log s\) has distinct finite lower and upper limits.
\end{abstract}

\begingroup
\setlength{\parskip}{0pt}
\small
\makeatletter
\renewcommand*\l@section[2]{%
  \addpenalty{-\@highpenalty}\vskip 0pt\relax
  \@dottedtocline{1}{0pt}{1.5em}{\bfseries #1}{#2}}
\makeatother
\tableofcontents
\endgroup

\clearpage
\section{The order of contact on the critical diagonal}\label{sec:intro}

Give each nearest-neighbor bond of \(\Z^2\) a random time of at least one. Travel from the origin to
\((m,n)\) in the first quadrant takes at least \(m+n\) units of time.
Equality requires a path of unit-time bonds that moves only east and
north. If the probability of a unit-time bond is high enough, the
lower bound is asymptotically sharp in a whole interval of directions.
At the critical probability only the diagonal remains. Can the limit
shape have positive curvature there once the flat edge has disappeared?
Theorem~\ref{thm:critical} answers this question by bounding the extra
time per unit displacement near the diagonal. Corollary~\ref{cor:useful}
then shows why uniform curvature requires a useful edge law.

\subsection{The critical atom and the time constant}

Let the edge times \((\tau_e)\) be independent with common law
\(\nu\) on \([1,\infty)\) and finite mean. The \textbf{passage time}
\(T(x,y)\) is the infimum of the sum of the edge times over all finite lattice paths
from \(x\) to \(y\). The paths may use either orientation of a bond.
For \(z\in\Z^2\) define the \textbf{time constant} by
\[
 \mu(z)=\lim_{k\to\infty}\frac{\E T(0,kz)}{k}
       =\inf_{k\ge1}\frac{\E T(0,kz)}{k}.
\]
The second equality follows from subadditivity and translation
invariance. Concatenation, reflection, and integer homogeneity give
a norm on rational vectors by scaling. The bounds
\(\|z\|_1\le\mu(z)\le\E\tau_e\,\|z\|_1\) give its unique continuous
extension to \(\R^2\). Here \(\mu(x,y)\) denotes its value at \((x,y)\).
The \textbf{limit shape} \(\mathcal B\) is the unit ball of \(\mu\).
It lies in the \textbf{unit diamond} \(\mathcal D=\{z:\|z\|_1\le1\}\).

Put \(p=\nu(\{1\})\) and call bonds of time one \textbf{open}.
The \textbf{oriented bond percolation threshold} \(\vec p_c\)
is the infimum of the probabilities \(p\) for which the origin
has a positive chance of starting an infinite open path with
steps \((1,0)\) and \((0,1)\). Durrett and Liggett \cite{DL}
identified the flat edge in Richardson's growth model. We use
Marchand's description of contact \cite{Marchand} in the form
given by Auffinger and Damron \cite[Theorem~1.2]{AD}.
Consider the side of \(\mathcal D\) in the first quadrant.
For \(p<\vec p_c\) the limit shape misses this side.
At \(p=\vec p_c\) the only point of contact is \((1/2,1/2)\).
For \(p>\vec p_c\) the contact set is a nondegenerate segment
centered at that point.

\begin{theorem}[Critical diagonal]\label{thm:critical}
Suppose \(p=\vec p_c\). There is a universal \(\delta>0\) such
that for some \(C<\infty\) and all sufficiently small \(0<|t|\),
\[
  0<\Phi(t):=\mu(1+t,1-t)-2\le C|t|^{2+\delta}.
\]
\end{theorem}

For example, the theorem applies when an edge takes time one with
probability \(\vec p_c\) and time two otherwise. The conclusion
concerns the deterministic limit shape. To see its geometric meaning,
put \(z(t)=(1+t,1-t)/(2+\Phi(t))\) on \(\partial\mathcal B\). Then
\[
  1-z_1(t)-z_2(t)=\frac{\Phi(t)}{2+\Phi(t)},\qquad
  z_1(t)-z_2(t)=\frac{2t}{2+\Phi(t)}.
\]
Up to fixed factors these are the normal distance to the supporting
line and the signed tangential displacement from the point of contact.
Write \(s=|z_1(t)-z_2(t)|/\sqrt2\) for the tangential distance and
\(h(s)=\operatorname{dist}(z(t),\partial\mathcal D)\) for the
\textbf{normal gap}. The \textbf{order of contact} describes how fast
\(h(s)\) tends to zero as \(s\downarrow0\). Theorem~\ref{thm:critical}
gives \(h(s)\le C s^{2+\delta}\). If \(\log h(s)/\log s\) converges,
we call its limit the \textbf{logarithmic contact exponent}.
The bound alone does not imply convergence.

\subsection{Why uniform curvature requires a useful law}

Auffinger and Damron \cite[Theorem~2.1]{AD} proved differentiability at
the endpoints of the flat edge, including their common position at
criticality. Coordinate symmetry then gives \(\Phi(t)=o(|t|)\).
Isolated contact with a tangent still allows
\(\Phi(t)\sim c t^2\) for \(c>0\). Theorem~\ref{thm:critical} rules
out a positive quadratic term. The symmetric second difference
divided by \(t^2\) tends to zero without any assumption of twice
differentiability in a neighborhood.

For Corollary~\ref{cor:useful} allow any minimum edge time
\(r=\inf\operatorname{supp}\nu\). Assume that \(\nu\) is a law on
\([0,\infty)\) with finite mean and \(\nu(\{0\})<1/2\).
Following van den Berg and Kesten \cite[Definition~(2.8)]{vdBK},
we call the law \textbf{useful} if
\[
 \nu(\{r\})<
 \begin{cases}
  1/2 & \text{if }r=0,\\
  \vec p_c & \text{if }r>0.
 \end{cases}
\]
At zero the threshold is that of ordinary bond percolation.
At a positive minimum it is the oriented threshold.

We say that \(\mu\) has \textbf{uniform curvature} if at every
Euclidean unit vector \(\xi\) it has the expansion
\[
 \mu(\xi+u)=\mu(\xi)+\ell_\xi(u)+q_\xi(u)+O(|u|^{2+\eta}),
 \qquad u\perp\xi ,
\]
where \(\ell_\xi\) is linear and \(q_\xi\) is quadratic with
\(q_\xi(u)\ge\lambda |u|^2\). The positive constants \(\lambda,\eta\),
the error bound, and the neighborhood size must be uniform in \(\xi\).

\begin{corollary}[Necessity of usefulness]\label{cor:useful}
If the time constant has uniform curvature, then the edge law is useful.
\end{corollary}

\begin{proof}
Suppose the law is not useful. Then \(r>0\) and
\(\nu(\{r\})\ge\vec p_c\). Dividing all times by \(r\) preserves
uniform curvature, so take \(r=1\). Above the threshold the flat
edge gives \(\Phi(t)=0\) near zero. At equality
Theorem~\ref{thm:critical} gives \(\Phi(t)=o(t^2)\).

In both cases \(\mu(1,1)=2\). Put \(\xi=(1,1)/\sqrt2\) and
\(e=(1,-1)/\sqrt2\). Interchanging coordinates sends \(e\) to
\(-e\) and fixes \(\xi\). Thus \(t\mapsto\mu(\xi+t e)\) is even.
Under uniform curvature its linear term would vanish, giving
\[
 \lim_{t\to0}\frac{\Phi(t)}{t^2}
 =\sqrt2\lim_{t\to0}\frac{\mu(\xi+t e)-\mu(\xi)}{t^2}
 =\sqrt2\,q_\xi(e)>0,
\]
a contradiction.
\end{proof}

\textbf{Sufficiency conditional on Theorem~A.}
For laws with a finite exponential moment, the curvature assertion
of Theorem~A of the unrefereed planar draft \cite{Planar} would
make usefulness and uniform curvature equivalent. Indeed, for a
useful law that assertion gives a boundary with positive
H\"older continuous curvature. The boundary is locally a
\(C^{2,\eta}\) graph. Each radial line meets it transversally
because the origin lies in the interior. Hence its gauge \(\mu\)
is \(C^{2,\eta}\) off the origin. The same assertion gives
\(g''\ge c>0\) on \([-1,1]\) for \(g(v)=\mu(1,v)\).
By lattice symmetry take \(\xi=(x,y)\) with \(x\ge |y|\).
Differentiating \(\mu(x,y)=xg(y/x)\) gives
\[
 D^2\mu(\xi)[u,u]
 =\frac{g''(y/x)}{x^3}(x u_2-y u_1)^2
 \ge c|u|^2\qquad(u\perp\xi).
\]
Taylor's theorem and compactness of the unit circle give the uniform
expansion with \(q_\xi(u)=D^2\mu(\xi)[u,u]/2\).

\begin{samepage}
\textbf{Strict convexity and curvature at the threshold.}
At \(p=\vec p_c\) three recent drafts \cite{Henriksson,Li,WuPeng}
state strict convexity on the square lattice under their respective
hypotheses. Strict convexity alone leaves the curvature at the
diagonal undetermined. For example, the strictly convex graphs
\(h(s)=s^2\) and \(h(s)=s^4\) both meet their tangent only at zero.
To our knowledge, Theorem~\ref{thm:critical} gives the first proof
that \(h(s)=o(s^2)\) at the oriented threshold. This estimate
establishes the necessity of usefulness in the one case left open
by the classical flat edge argument.
\par\end{samepage}

\subsection{The right edge and the order of contact}

Return to edge times of minimum one with critical mass at one.
How small can the gap be? Start open oriented paths from the
half-line \(x+y=0,\ x-y\le0\). At level \(x+y=n\) let the
\textbf{right edge} \(R_n\) be the largest value of \(x-y\) reached.
Write \(v_n=\Var R_n\). For the two-time law take the first dyadic
height \(n\ge2\) at which \(\E\max(R_n,0)\le n|t|\).
Theorem~\ref{thm:contact-order} gives \(\Phi(t)\asymp1/n\).
Here \(\asymp\) means that the ratio stays between positive constants.

The law has a \textbf{gap above one} if \(\nu((1,1+\epsilon))=0\)
for some \(\epsilon>0\). For such laws at criticality,
Corollary~\ref{cor:contact-exponents} relates the contact exponent
to the growth of \(v_n\).
If \(\log v_n/\log n\) tends to \(\alpha\), the contact exponent
is \(2/(2-\alpha)\).
Conversely, if the contact exponent exists for any such law,
the lower and upper limits in Corollary~\ref{cor:contact-exponents}
force the variance exponent to exist.

When times above one can approach one arbitrarily closely, the
gap can decay faster than every power of \(s\).
Theorem~\ref{thm:contact-range} constructs examples in which
\(\log h(s)/\log s\) has the same lower limit as for the two-time
law and any prescribed upper limit at least as large as that law's
upper limit. Theorem~\ref{thm:contact-finite} gives a finite
expression asymptotic to \(h(s)\) for every law considered at
criticality.

The box-crossing theorem of Duminil-Copin, Tassion, and Teixeira
\cite{DCTT} supplies a transverse scale \(w_n\) at height \(n\).
Their Propositions~4.1 and~4.2 give \(v_n\asymp w_n^2\) and
\(w_n\ge c n^{2/5}\). To see which improvement matters here, apply
Lemma~\ref{lem:tilt} at the slope \(t=w_n/n\). It gives
\(\Phi(t)/t^2\le Cn/w_n^2\). For this upper bound to vanish we need
\(w_n/\sqrt n\to\infty\).

Section~\ref{sec:spread} first exposes one row at a time. Behind the
rightmost occupied site there are gaps on many scales. A bond at the
left end of such a gap can influence the final position even if many
rows remain. The separate contributions give \(w_n^2\ge c n\log n\).
The logarithmic gain already gives \(\Phi(t)=o(t^2)\).
Section~\ref{sec:power-spread} then exposes \(h\) rows at a time.
A gap now has to be accompanied by a path that can survive through
the block. Each successful test contributes at least \(c w_h^2\)
to the variance. Comparing two scales in this way allows iteration
at a fixed ratio of heights. The resulting power gain yields
Theorem~\ref{thm:critical}.

Throughout, \(c,C\) denote positive constants that may change between
occurrences. The constants in Sections~\ref{sec:spread} and~\ref{sec:power-spread}
are universal. Passage-time bounds may depend on \(\nu\).

\cdsection{The cost of crossing a critical rectangle}\label{sec:critical}

Write \(X=z_1-z_2\) and \(N=z_1+z_2\) for a lattice point \(z\).
The image consists of the pairs with \(X\equiv N\pmod 2\).
Each east or north step increases the level \(N\) by one and
changes the column \(X\) by \(1\) or \(-1\). We orient each bond
toward the higher level. An oriented path is a permissible competitor
for the original undirected passage time.

\textbf{Crossing probabilities.}
At bond density \(p\), write
\hypertarget{crossing-probabilities}{\(H_p(u,t),V_p(u,t)\)} for the probabilities of open oriented crossings
of \([0,u]\times[0,t]\) from left to right and bottom to top, respectively.
The endpoints are free on the specified sides. Here edges of time one are open,
so \(p=\vec p_c\). At criticality we omit the subscript.
\hypertarget{origin-crossings}{For all sufficiently large \(n\),
\href{https://arxiv.org/pdf/1610.10018\#page=4}{Theorem~1.3 of
Duminil-Copin, Tassion, and Teixeira}%
~\cite{DCTT}} gives a positive integer \(w=w_n\) and a
uniform \(\rho>0\) with
\[
 \rho\le H(3w,n)\le H(w,3n)\le1-\rho,\qquad
 \rho\le V(w,3n)\le V(3w,n)\le1-\rho .
\]
We use rectangles with integral sides. Translation by \((x,j)\)
preserves the lattice when \(x\equiv j\pmod2\). Reflection about a
vertical lattice column reverses the horizontal direction of crossing.
Both kinds of crossing follow the oriented bonds, so the level
strictly increases even along a horizontal crossing.

\begin{lemma}[Cost of a tilt]\label{lem:tilt}
With \(w_n\) as above, \(\Phi(w_n/n)\le C/n\).
Thus \(\Phi(t)\le C/n\) whenever \(|t|\le w_n/n\).
\end{lemma}
\begin{proof}
\MakeLinkTarget*{diag-cuts}%
\textbf{Crossing cost.}
For a vertical crossing of the \(w\times3n\) rectangle or a horizontal crossing
of the \(3w\times n\) rectangle, let \(K\) be the fewest closed edges required.
Then \(\Prob(K\ge k)\le(1-\rho)^k\) for integers \(k\ge1\).
Indeed, on \(\{K\ge k\}\) let \(A_i\) consist of the vertices
reachable from the starting side with at most \(i\) closed edges,
for \(0\le i<k\). Each \(A_i\) separates the starting side from
the target side. An oriented bond leaving \(A_i\) within the
rectangle is closed, and the least numbers of closed bonds needed to
reach its tail and head are exactly \(i\) and \(i+1\).
Thus the \(k\) outgoing cuts are disjoint sets of closed bonds.
Each cut alone certifies the absence of an open crossing. Applying the
\href{https://sites.math.northwestern.edu/~auffing/papers/vBK.pdf}{van den Berg--Kesten inequality}%
~\cite{BK}\ to the closed indicators proves the tail bound.

Choose a crossing \(\pi\) attaining \(K\) by a fixed ordering that uses
only the open and closed indicators. Conditional on these indicators,
each selected closed bond has the original law conditioned on
\(\tau_e>1\). Hence
\[
 \E\sum_{e\in\pi}(\tau_e-1)=\E K\,\E(\tau_e-1\mid \tau_e>1)\le C .
\]
Only a first moment of the closed-bond time is needed here.

\textbf{Joining rectangles.}
For \(j=0,\ldots,m\) take vertical crossings in the translates of
\([0,w]\times[0,3n]\) by \((2jw,2jn)\). During the overlap of successive
rectangles use a left-to-right crossing of
\[
  [2jw,(2j+3)w]\times[(2j+2)n,(2j+3)n]\qquad(0\le j<m).
\]
Two oriented paths that exchange horizontal order meet at a vertex.
Indeed, at common levels their column difference is even and changes
by at most two per step. In particular the horizontal crossing meets
the two vertical crossings in order, since their strips are disjoint.
The incoming junction on each intermediate vertical crossing precedes
the outgoing one because their level intervals are disjoint.
Figure~\ref{fig:tiles} shows one junction between strips.
\begin{figure}[htbp]
\centering
\begin{tikzpicture}[x=1.6cm,y=.74cm,font=\small]
 \fill[blue!8] (0,0) rectangle (1,3);
 \fill[blue!8] (2,2) rectangle (3,5);
 \fill[teal!14] (0,2) rectangle (3,3);
 \draw[blue!60!black] (0,0) rectangle (1,3) (2,2) rectangle (3,5);
 \draw[teal!70!black] (0,2) rectangle (3,3);
 \foreach \y/\lab in {0/0,2/2n,3/3n,5/5n} {
  \draw[black!48,dotted] (-.32,\y)--(3.27,\y);
  \node[left] at (-.34,\y) {\(\lab\)};
 }
 \foreach \x/\lab in {0/0,1/w,2/2w,3/3w} {
  \node[below] at (\x,-.05) {\(\lab\)};
 }
 \draw[thick,gray,dashed] (0,2.06)--(.55,2.24)--(.74,3)
    (2.25,2)--(2.6,2.74)--(3,2.95);
 \draw[very thick,blue!65!black,->] (.38,0)--(.75,.98)--(.33,1.61)--(.55,2.24);
 \draw[very thick,teal!65!black,->] (.55,2.24)--(1.25,2.46)--(1.95,2.53)--(2.6,2.74);
 \draw[very thick,blue!65!black,->] (2.6,2.74)--(2.29,3.38)--(2.68,4.25)--(2.39,5);
 \fill (.55,2.24) circle (2.1pt) (2.6,2.74) circle (2.1pt);
 \draw[->] (3.56,2.05)--(3.56,4.32) node[above] {\(N\)};
\end{tikzpicture}
\caption{Two vertical crossings joined in their common levels.
The solid route advances by one strip. The unused parts of the three
crossings are dashed. The drawing suppresses the individual lattice steps.}
\label{fig:tiles}
\end{figure}
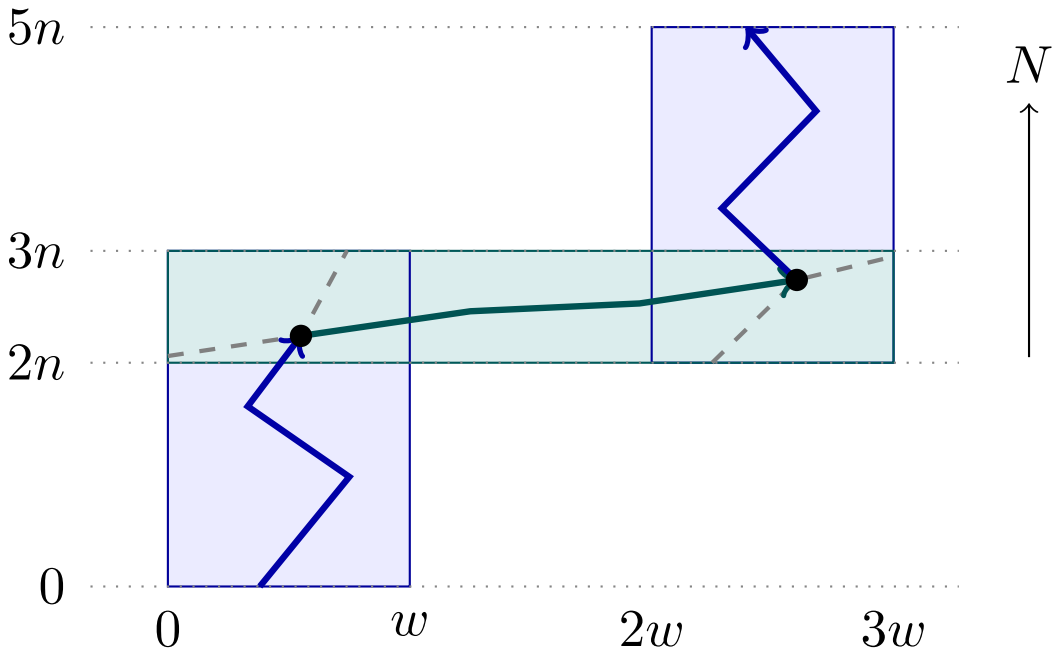

Concatenation gives an oriented path from level zero to level
\((2m+3)n\). Its excess is at most the sum of the excesses of all
\(2m+1\) crossings, so its expected excess is at most \(C(2m+1)\).
No independence between the crossings is required.

Join the random endpoints to \((0,0)\) and \((2mw,2mn)\) in
\((X,N)\) coordinates. A deterministic zigzag of length \(O(w+1)\)
visits all possible endpoints in each end row. At the last strip,
add a deterministic path of length \(O(n+w)\) back down \(3n\) levels
to the target. The total cost of these fixed paths dominates the
cost used for the joins and has expectation \(O(n+w)\).
In the original coordinates the target is \(m(n+w,n-w)\). Therefore
\[
 mn\,\mu(1+w/n,1-w/n)
 \le \E T\big(0,m(n+w,n-w)\big)
 \le (2m+3)n+C(2m+1)+C(n+w).
\]
Divide by \(mn\) and let \(m\to\infty\) with \(n\) fixed.
Homogeneity gives \(\Phi(w_n/n)\le C/n\). The function \(\Phi\) is even
and convex, hence nondecreasing on \([0,\infty)\).
\end{proof}

\textbf{Why the crossing width matters.}
At \(t=w_n/n\) the bound on the crossing cost gives
\[
  \frac{\Phi(w_n/n)}{(w_n/n)^2}\le C\,\frac{n}{w_n^2}.
\]
The lower bound \(w_n\ge c n^{2/5}\) of
\href{https://arxiv.org/pdf/1610.10018\#page=20}{Duminil-Copin, Tassion, and Teixeira, Proposition~4.2}
leaves an upper bound of order \(n^{1/5}\) on the ratio.
Lemma~\ref{lem:spread} below gives \(w_n\ge c\sqrt{n\log n}\)
for large \(n\), so the ratio is \(O(1/\log n)\). For any small
\(|t|>0\), take \(n=\lfloor a|t|^{-2}\log(1/|t|)\rfloor\)
with \(a>0\) sufficiently small. Then \(w_n/n\ge|t|\).
Marchand's theorem and Lemma~\ref{lem:tilt} now give
\[
  0<\Phi(t)\le C\,\frac{t^2}{\log(1/|t|)}.
\]
To obtain the power in Theorem~\ref{thm:critical} we will apply the
same comparison with the larger widths supplied by Theorem~\ref{thm:block}.

\cdsection{Spread of critical oriented percolation}
\label{sec:spread}
At bond density \(p=\vec p_c\), start
\hypertarget{critical-spread}{oriented bond percolation}
from \(X\le0\) at level zero.
Let \(S_j\) be the set of columns reached at level \(j\).
The right edge is \(R_j=\max S_j\).
Write \(m_j=\E R_j\). Almost surely each \(S_j\) extends indefinitely to
the left, by independent trials on disjoint paths. Use the same open
edges for all starting sets. Write \(R_k^x\) for the rightmost site
after \(k\) steps starting from the half-line ending at \(x\), with
coordinates shifted to the appropriate parity.
A site is \textbf{occupied} at level \(j\) if it belongs to \(S_j\).
By a \textbf{descendant} we mean the endpoint of an open oriented path from
the site in question. Write \(\mathcal F_j\) for the information
in all bonds with lower endpoint strictly below level \(j\).
All the right edges at a fixed finite time have finite second moments.
For instance, the number of disjoint parallel paths of that length
tried before the first open one has a geometric tail.

\begin{lemma}\label{lem:spread}

For all large \(n\),
\[
  c n\log n\ \le\ \Var R_n\ \le\ C w_n^2 .
\]
\end{lemma}

\begin{proof}
The upper bound and the following estimates are from
\href{https://arxiv.org/pdf/1610.10018\#page=3}{Duminil-Copin, Tassion, and
Teixeira, Theorem 1.2} and their
\href{https://arxiv.org/pdf/1610.10018\#page=16}{Proposition 4.1}
with \href{https://arxiv.org/pdf/1610.10018\#page=18}{(4.4)}.
In particular, \(\Var R_h\asymp w_h^2\) by part (ii) of
Proposition~4.1.
For some \(0<\gamma<1\), writing \(x^+=\max(x,0)\),
\[
 c h^{2/5}\le w_h\le C h^{1-\gamma},\qquad
 c w_h\le \E R_h^+\le\E|R_h|\le C w_h .
\]
We first prove the logarithmic gain by exposing one row at a time.
The aim is to find occupied sites followed on their right by vacant
intervals of different lengths. At each site we will bound the
effect of the outgoing right bond on the expected final position.
The effects can then be squared and added.

\hypertarget{crossing-tools}{\textbf{Two consequences of the crossing estimates.}}
Write \hyperlink{origin-crossings}{\(w=w_h\)} with \(h\) sufficiently large.
First, the probability of a rightward crossing of a strip of width
\(Lw\) within a fixed window of \(2h\) rows is at most \(C e^{-cL}\). A crossing must traverse \(\lfloor L\rfloor\)
consecutive strips of width \(w\). The strips have disjoint internal
bonds. For each strip extend the time window to \(3h\) rows, starting
one level earlier if needed to match the parity of the starting column.
The crossing probability in the original window is at most
\(H(w,3h)\le1-\rho\). This argument gives the same estimate for a
leftward crossing. In particular a path from \(X\le0\) reaches
\(X\ge Lw\) by level \(2h\) with probability at most \(C e^{-cL}\).

Second, for any interval \(I\) of length at most \(Bw\), with probability
at least \(q_B=\rho^{8(B+2)}\) no site in \(I\) has a descendant
\(h\) levels later or sends a path outside the enlargement of \(I\)
by \(2w\) on each side during those \(h\) steps.
Here and below a test for exit stops a path at its first exit.

To see this, cover \(I\) by middle thirds of rectangles of width
\(3w\) and height \(h\). Align the left side of each rectangle
with the parity of its bottom row. Start the first middle third at
or just to the left of the leftmost site of \(I\), and advance by
\(2\lfloor w/2\rfloor\) columns at each step. At most \(2B+3\)
rectangles suffice for \(w\ge2\), all within the enlargement.
In each rectangle prevent a vertical crossing and both outward
horizontal crossings of the two side thirds. Each failure has
probability at least \(\rho\) by Section~\ref{sec:critical}.
A path from the middle third cannot escape or reach the top.
\href{https://sites.math.northwestern.edu/~auffing/papers/vBK.pdf\#page=8}{Harris's inequality}%
~\cite{Harris}\ multiplies the lower
bounds for these decreasing events. Since \(3(2B+3)\le8(B+2)\),
the product gives the stated estimate. The forcing event uses only internal
bonds in the enlargement. Time reversal gives the corresponding
bound for absence of ancestors.

\textbf{Averaging over the row.}
Fix a large even \(h\le n^{\gamma/2}\).
Let \(J=\{j:n/3\le j\le n/2\}\), let a bar denote the average over
\(j\in J\), and put \(k=n-j-1\). For \(l\ge h\) define
\[
  d_{h,l}=m_h+m_{l-h}-m_l\ge0 .
\]
To see the sign, fill all vacant sites to the left of \(R_h\)
at level \(h\). The enlarged set has conditional expected right edge
\(R_h+m_{l-h}\) at level \(l\). Thus \(d_{h,l}\) is the expected gain from filling.
Uniformly in the indicated \(h\),
\[
 \overline{\E|R_j-R_{j-h}|}+\overline{\E|R_{j+h}-R_j|}
       +\overline{d_{h,k}}\ \le\ C_0 w .
\]
Fill in the earlier row to bound the mean positive part of either
increment by \(\E R_h^+\). Use \(|z|=2z^+-z\). Each signed difference
averages to \(O(h n^{-\gamma})=O(1)\) by cancellation. For instance,
writing \(j_0=\min J\) and \(j_1=\max J\) gives
\[
 \sum_{j\in J}(m_j-m_{j-h})=
 \sum_{i=0}^{h-1}(m_{j_1-i}-m_{j_0-1-i}) .
\]
Since \(|m_i|\le Cn^{1-\gamma}\) for these indices, the two
end sums give the claimed bound after division by \(|J|\).
The same cancellation applied to \(m_{k-h}-m_k\), together with
\(|m_h|\le Cw\), bounds the average of \(d_{h,k}\).

\hypertarget{site-gain}{\textbf{Effect of adding one site.}}
Call a row \(j\) \textbf{admissible for \(h\)} if \(d_{h,k}\le 8 C_0 w\).
At most an eighth of \(J\) is excluded. Take an even integer
\(L\) in \([Aw,Aw+2]\) for a large fixed \(A\). In a fresh
environment of \(k\) rows starting at level zero let \(B_x\) be the event that paths from the
half-line ending at \(x\) stay strictly to the left of \(x+2L\) for
the first \(h\) steps. At every admissible row we claim
\[
  \E[(R_k^0-R_k^{-2})\mathbf1_{B_0}]\ge1 .
\]
The unrestricted expectation is two by translation. To retain a
fixed fraction after restriction, add the sites \(-L+2,-L+4,\ldots,0\)
one by one. The event \(B\) that paths from \(X\le0\) stay strictly
left of \(L\) up to step \(h\) implies all their events \(B_x\).
Translation and monotonicity give
\[
 \frac L2\,\E[(R_k^0-R_k^{-2})\mathbf1_{B_0}]
 \ \ge\ \E[(R_k^0-R_k^{-L})\mathbf1_B] .
\]
To estimate the loss on \(B^c\), condition on the first \(h\) rows
of the fresh environment, denoting their sigma field by \(\mathcal F_h\). For \(x=0,-L\), set
\[
 U_x=R_h^x+m_{k-h}-\E[R_k^x\mid\mathcal F_h]\ge0,\qquad
 \E U_x=d_{h,k}.
\]
The conditional difference of means is at most \(R_h^0-R_h^{-L}+U_{-L}\).
Consequently
\[
 \E[(R_k^0-R_k^{-L})\mathbf1_{B^c}]
 \le L\Prob(B^c)+2\E|R_h|+d_{h,k}\le L/2.
\]
For the first inequality use \(R_h^0-R_h^{-L}\le
L+|R_h^0|+|R_h^{-L}+L|\). For the second choose \(A\) large.
The crossing tail gives \(\Prob(B^c)\le Ce^{-cA}\), and the last
two terms are \(O(w)\) by admissibility.
Subtracting the loss from \(\E(R_k^0-R_k^{-L})=L\) leaves
at least \(L/2\) on \(B\). Division by \(L/2\) gives the claimed
lower bound of one on the restricted expectation.

Choose an integer \(G>4A+10\). Suppose \(x\in S_j\) and
\[
 S_j\cap(x,x+Gw]=\varnothing,\qquad R_j-x\le b w
\]
for fixed \(b>G\). Conditional on the past through level \(j\), opening
the bond from \(x\) to \(z=x+1\) instead of closing it increases the
conditional mean of \(R_n\) by at least \(q_{b+2}\) on admissible rows.
To see this, keep the other bonds of this step fixed. The possible
other reached sites at level \(j+1\) lie either at or left of \(z-2\),
or in \([z+Gw-2,z+(b+2)w]\). Apply the
\hyperlink{crossing-tools}{local extinction test} to the latter interval.
The test uses only bonds strictly right of \(z+2L\) in the next \(h\)
rows. It is independent of \((R_k^z-R_k^{z-2})\mathbf1_{B_z}\).
Indeed, stop at the first hit of the cutoff by a path from the half-line
ending at \(z\). On a hit the product is zero. Without a hit both
reached sets at step \(h\) are determined to the left of the cutoff,
and the continuation uses later rows.
When the right-hand sites die out, adding \(z\) gives
at least the gain for the filled half-line ending at \(z-2\). Indeed, if \(Y\) is the rightmost descendant of \(z\) (or
\(-\infty\) if there is none), the gain over a previous maximum \(r'\)
is \((Y-r')^+\), decreasing in \(r'\). On all other outcomes the gain is nonnegative. The claim about
\(B_z\) now gives the asserted lower bound.

\textbf{Finding vacant intervals.}
We next fix \(b\), independently of \(h,n\), so that for some
\(\eta>0\) the event below has average probability at least \(\eta\)
over \(J\). It requires an admissible row and an \(x\in S_j\) with
\[
 w\le R_j-x\le b w,\qquad S_j\cap(x,x+Gw]=\varnothing .
\]
For a constant \(D>2\), consider the interval at level \(j\)
\[
 I=[R_{j-h}-(D+G+3)w,\ R_{j-h}-Dw] .
\]
Given the past through \(j-h\), the probability that \(I\) has no ancestors
at level \(j-h\) is at least \(q=q_{G+3}\), uniformly in \(D\).
Choose \(D\) so large that
\(|R_j-R_{j-h}|>(D-1)w\) has average probability at most \(q/8\).
When \(|R_j-R_{j-h}|\le(D-1)w\), \(I\) lies between distances \(w\) and \(B w\) behind \(R_j\),
where \(B=2D+G+4\).

We need an occupied site left of \(I\). If \([R_j-bw,R_j-Bw]\) is empty,
all sites in the last \(Bw\) columns die out within \(h\) steps with conditional
probability at least \(q_B\). The chance that any site left of \(R_j-bw\)
reaches \(R_j-bw/2\) or farther by level \(j+h\) is at most \(C e^{-cb}\).
For large \(b>2B\), the conditional probability of a retreat by
\(bw/2\) is thus at least \(q_B/2\) if \([R_j-bw,R_j-Bw]\) is empty.
By the averaged increment bound the interval is empty with average probability
at most \(4C_0/(b q_B)\). Choose \(b\) to make this bound at most \(q/8\).
If the interval contains an occupied site, take the last occupied site before \(I\).
When \(I\) has no ancestors, the empty sites in \(I\) give the gap of length \(Gw\). Admissibility is
deterministic, so the average probability is at least
\((7/8)q-q/8-q/8\ge q/2\).

\textbf{Summing orthogonal contributions.}
Choose at least \(c\log n\) even values of \(h\le n^{\gamma/2}\) for
which the distance intervals \([w_h,bw_h]\) are disjoint. Indeed,
\(\E R_h^+\) is comparable to \(w_h\), grows at least as \(c h^{2/5}\),
and increases by at most two in two steps. Use its first passages at
even times above a geometric sequence of thresholds with sufficiently
large ratio. The overshoot at each first passage is at most two,
and the last even height below \(n^{\gamma/2}\) reaches a threshold
of order \(n^{\gamma/5}\).

Return to the original process and put
\(M_j=\E[R_n\mid\mathcal F_j]\). For each selected \(h\) for which the
event above holds, select one such \(x\) measurably from \(\mathcal F_j\).
Let \(N_j\) count the selections. They use distinct outgoing right
bonds. Given \(\mathcal F_j\), their centered indicators are orthogonal,
each of variance \(p(1-p)\). For each selected bond with open indicator
\(Y\), the coefficient in the orthogonal projection of \(M_{j+1}-M_j\)
onto these centered indicators is
\[
 \frac{\E[(M_{j+1}-M_j)(Y-p)\mid\mathcal F_j]}{p(1-p)}
 =\E[R_n\mid\mathcal F_j,Y=1]-\E[R_n\mid\mathcal F_j,Y=0]
 \ge q_{b+2}.
\]
At each chosen scale the probability of finding such a site
averages at least \(\eta\) over \(J\). Hence
\(\sum_{j\in J}\E N_j\ge c|J|\log n\).
Summing the squared projection norms and using orthogonality
of the martingale differences across rows gives
\[
 \Var R_n\ge\sum_{j\in J}\E (M_{j+1}-M_j)^2
 \ge p(1-p)q_{b+2}^2\sum_{j\in J}\E N_j
 \ge c n\log n .
\]
The fresh bonds are independent given the past. The events
selecting the sites may be dependent across scales.
\end{proof}

\cdsection{Rate of superdiffusion of the critical right edge}
\label{sec:power-spread}
For the \hyperref[sec:spread]{right edge} put \(v_n=\Var R_n\), with
\(n\) the level in oriented percolation.
Retain the exponent \(\gamma\) in the bound \(w_n\le Cn^{1-\gamma}\).
Let \(\alpha_*,\alpha^*\) be the lower and upper limits of
\(\log v_n/\log n\). The result below gives a polynomial improvement
over the logarithmic factor in Lemma~\ref{lem:spread}.

\begin{theorem}\label{thm:block}
There are \(c,\varepsilon>0\) such that for all large integers \(n\ge h\),
\[
 \frac{v_n}{v_h}\ge c(n/h)^{1+\varepsilon}.
 \qquad\text{In particular}\qquad
 1+\varepsilon\le\alpha_*\le\alpha^*\le2-2\gamma .
\]
\end{theorem}

\textbf{Proof of Theorem~\ref{thm:block}.}
For large dyadic \(h\) and large \(n/h\) we prove
\begin{equation*}\label{eq:width-iteration}
  \frac{w_n^2}{n}\ge c\log(n/h)\,\frac{w_h^2}{h}.
  \tag{*}
\end{equation*}
Revealing \(h\) rows at once contributes at least \(c w_h^2\) to the
conditional variance per selected gap. Two occupied strips keep the
gap open while we vary the starting row. Sections~\ref{sec:compare-scales}
through~\ref{sec:iterate-blocks} give the proof.
The point of \eqref{eq:width-iteration} is that its logarithm
depends on a ratio. Choose a fixed \(A\) large enough that \(c\log A\ge2\).
Then \(w_n^2/n\) at least doubles each time the height is multiplied by
\(A\). The one-row argument estimated \(w_n^2/n\) from a
single fixed starting scale.

\cdsubsection{Comparing scales}
\label{sec:compare-scales}
There are three time scales. The block has height \(h\), a gap persists
over part of an interval of length \(H\), and \(n\) is the final time.
The notation \(H(a,b)\) with two arguments still denotes the horizontal
crossing probability of Section~\ref{sec:critical}.
The following scales will be used together.
\begin{center}
\begin{tabular}{@{}ccl@{}}
\hline
Height & Width & Role in the proof\\
\hline
\(h\) & \(w=w_h\) & Height of the block of bonds to be revealed\\
\(H\) & \(W=w_H\) & Time available to keep two groups of sites apart\\
\(n\) & \(w_n\) & Level at which the right edge is measured\\
\hline
\end{tabular}
\end{center}

Use the \hyperlink{crossing-tools}{crossing and extinction estimates} of
Section~\ref{sec:spread}. Their proofs apply at any sufficiently large
scale \(r\), independently of \(n\). In particular, a horizontal crossing
of width \(B w_r\) in \(2r\) rows has probability at most \(Ce^{-cB}\).
For large \(s\ge r\) we claim
\[
 c(s/r)^{\delta_1}\le w_s/w_r\le C(s/r)^{1-\delta_2}
 \quad\text{for some }\delta_1,\delta_2>0.
\]
First \(w_r\le Cw_s\), since \(H(3w_r,r)\ge\rho\) and the horizontal
tail at scale \(s\) applies. If \(w_s\le 2w_r\), a vertical crossing
of width \(w_s\) and height \(3s\) must survive \(\lfloor 3s/r\rfloor\)
independent opportunities for extinction, each of probability at least
\(q_2\). Since \(V(w_s,3s)\ge\rho\), this bounds \(s/r\). Hence
\(w_{Ar}>2w_r\) for a fixed large integer \(A\). Iterate and use the
first comparison for the remaining factor. For the upper bound, iterate
\href{https://arxiv.org/pdf/1610.10018\#page=21}{Duminil-Copin, Tassion, and Teixeira (4.15)},
\(\E R_{2r}^+\le(2-c_9)\E R_r^+\), up to the first \(2^i r\ge s\).
Use \(w_s\le Cw_{2^i r}\) and \(\E R_r^+\asymp w_r\).

\hypertarget{long-crossing}{\textbf{Crossing a longer rectangle.}}
For each fixed \(B>0\), \(H(Bw_h,h)\ge c_B>0\) for large dyadic \(h\)
and integral \(Bw_h\). Take \(\ell=h/J\) for a large fixed power of two
\(J\). Place \(3w_\ell\)-wide, \(\ell\)-high horizontal crossings with
successive offsets \((2w_\ell,2\ell)\). Join each pair in its common
columns by a vertical crossing of width \(w_\ell\) and height \(3\ell\).
The crossings meet in order by planarity. With \(J/2\) horizontal
rectangles the chain fits in height \(h\) and spans at least
\(Jw_\ell\ge Bw_h\) by the upper comparison.
Indeed \(Jw_\ell/w_h\ge cJ^{\delta_2}\).
Stop at the desired column.
Harris's inequality gives a lower bound \(\rho^J\).

\textbf{Admissible rows.}
Choose a dyadic intermediate scale \(H\) with \(A_0h\le H\le n/32\),
where \(A_0\) will be fixed large. Put \(w=w_h,\ W=w_H\).
Average over integers \(s\in[n/3,n/2]\) and \(0\le i<H\), writing
\(j=s+i,\ t=j+h,\ k=n-t\). For \(r=h,H\) the averages satisfy
\[
 \overline{d_{r,k}}\le Cw_r,\qquad
 \overline{\E|R_{s-H}-R_{s-2H}|}\le CW .
\]
Indeed, for each \(i\), signed differences of means at lag \(r\)
average over \(s\) to \(O(rw_n/n)=O(w_r)\) by cancellation and the
scale comparison. Fill the earlier row to bound the positive increment
as in Section~\ref{sec:spread}.
For the two scales call \(j\) \textbf{admissible}
if \(d_{r,k}\le C_0 w_r\) for both \(r=h,H\).
For fixed large \(C_0\), at least \(7/8\) of the pairs are admissible.
Call \(s\) \textbf{good} if at least half its \(i\)'s give admissible rows.
At least \(3/4\) of the \(s\)'s are good.

\hypertarget{discard-gain}{\textbf{A bound for discarding events.}}
In the fresh environment starting at \(t\), let
\(\Delta=R_k^v-R_k^u\) for \(u<v\) of the row parity. For \(r\le k\)
and an event \(F\) determined by the first \(r\) rows, conditioning as in the
\hyperlink{site-gain}{single-site argument} gives
\[
 \E[\Delta\mathbf1_F]\le (v-u)\Prob(F)+2\E|R_r|+d_{r,k}.
\]
For \(r=H\) on admissible rows let \(B_z\) require all paths from
the half-line ending at \(z\) to stay left of \(z+M W\) for \(H\) steps.
Then for fixed sufficiently large \(M\),
\[
 \E[(R_k^z-R_k^{z-2})\mathbf1_{B_z}]\ge1 .
\]
Indeed, apply the discarded-gain bound to an even interval of length
near \(MW/4\) and the event of a rightward excursion by that length.
The loss is at most half the length for large \(M\). Telescope as in the
\hyperlink{site-gain}{single-site argument}. Only \(d_{H,k}\le C_0 W\)
and the crossing bounds enter the choice of \(M\).

\cdsubsection{A gap with a surviving path on its left}
\label{sec:surviving-gap}
Choose a large multiple \(S\) of four with \(S\ge M>12\).
Put \(G=2S,\ b=10S\). For a fixed \(L\) and large enough \(A_0\),
we will find on average over \((s,i)\) a probability bounded below
that \(j\) is admissible and some \(x\in S_j\) satisfies
\[
 W\le R_j-x\le bW,\qquad S_j\cap(x,x+GW]=\varnothing,\qquad
 \Prob(P_x\mid\mathcal F_j)\ge\tfrac12 .
\]
Here \(P_x\) requires an open path from \(S_j\cap(-\infty,x]\) to
level \(j+2h\) inside \([x-Lw,x+Lw]\). Call such a site \textbf{qualifying}. The three tests are
\(\mathcal F_j\)-measurable. The third concerns a conditional probability,
so all three can be checked before any of the next \(h\) rows is revealed.
We first arrange the gap and occupied sites on both sides of it.

\hypertarget{separated-strips}{\textbf{Reaching two separated strips.}}
Put \(X=R_{s-2H}\). In this construction write \([a,b']\) for the
columns from \(X+aW\) to \(X+b'W\). Let \(\mathcal A_s\) require a path
from \(S_{s-2H}\) to level \(s-H\) staying in \([-S,S]\).
Then \(\overline{\Prob(\mathcal A_s)}\ge7/8\) for large \(S\).
Indeed, \(R_{s-H}<X-SW/2\) has average probability at most \(C/S\).
Otherwise, a path attaining \(R_{s-H}\) which leaves the interval
must cross \([-S,-S/2]\) or \([0,S]\) to the right in \(H\) rows.
The horizontal tail bounds both probabilities given \(\mathcal F_{s-2H}\).

During the first \(H\) rows require horizontal crossings in
both directions across \([-4S,4S]\), each of probability at least
\(c_{8S}>0\) by the \hyperlink{long-crossing}{longer crossing argument}.
In the next \(H\) rows require the time-reversed
\hyperlink{crossing-tools}{extinction event} for the interval
\([-2S,2S]\) at level \(s\). It has probability at least \(q_{4S}\),
uses only columns in \([-2S-2,2S+2]\), and leaves \([-2S,2S]\)
empty at \(s\).
Let \(E_s\) be the intersection of these requirements
with \(\mathcal A_s\). Given the past through \(s-2H\), Harris's inequality
applies to the increasing events in the first interval, and the
empty interval uses fresh bonds. Thus
\[
 E_s\in\mathcal F_s,\qquad
 \Prob(E_s)\ge q_{4S}\,c_{8S}^2\,\Prob(\mathcal A_s).
\]

\begin{cdpicture}
\begin{tikzpicture}[x=.76cm,y=1.18cm,font=\small]
 \fill[blue!9] (-7,0) rectangle (-6,3);
 \fill[blue!9] (6,0) rectangle (7,3);
 \fill[teal!9] (-1.65,0) rectangle (1.65,1);
 \fill[black!9] (-4,1) rectangle (4,2);
 \foreach \x in {-3.45,3.03} {\fill[orange!25] (\x,2) rectangle (\x+.42,3);}
 \fill[orange!25] (7,0) rectangle (7.42,3);
 \foreach \x in {-3.45,3.03}
   \draw[black!65,densely dashed] (\x,2) rectangle (\x+.42,3);
 \draw[black!65,densely dashed] (7,0) rectangle (7.42,3);
 \foreach \y/\lab in {0/s-2H,1/s-H,2/s,3/s+H}{
   \draw[black!42] (-7,\y)--(7.42,\y);
   \node[left] at (-7.05,\y) {\(\lab\)};
 }
 \draw[very thick,blue!70!black] (-6.6,0)--(-6.3,.8)--(-6.75,1.5)--(-6.45,2.2)--(-6.7,3);
 \draw[very thick,blue!70!black] (6.7,0)--(6.25,1.5)--(6.6,2.1)--(6.35,3);
 \draw[very thick,teal!75!black] (-1.12,0)--(-.5,.38)--(-.72,.75)--(-.19,1);
 \draw[thick,->] (-7,.13)--(7,.84);
 \draw[thick,->] (7,.13)--(-7,.84);
 \node at (0,1.49) {no ancestors};
 \draw[very thick] (-3.45,2)--(3.45,2);
 \node at (0,2.48) {gap};
 \node[below] at (-6.65,0) {\(-4S\)};
 \node[below] at (6.7,0) {\(4S\)};
 \node[below] at (0,0) {\(0\)};
\end{tikzpicture}

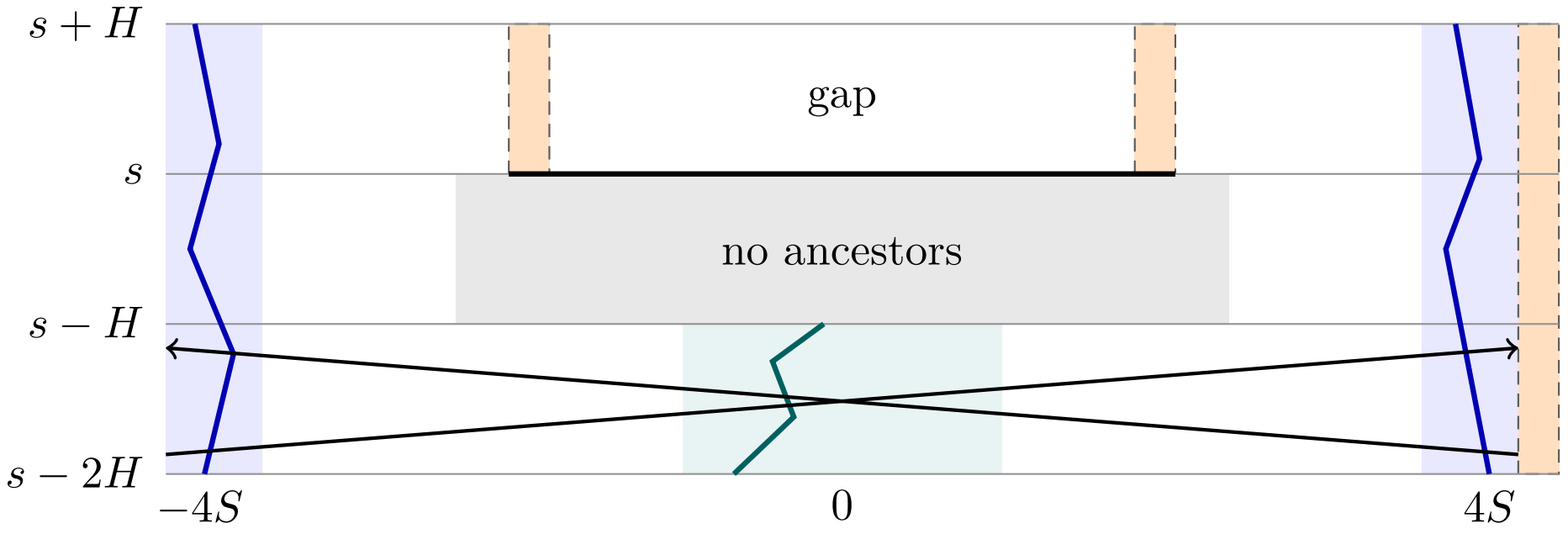
\cdCaption{The central path meets both horizontal crossings.
The two outer paths carry the connections forward. The dashed strips
exclude crossings into the gap or past the right barrier.
The column labels are relative to \(X\) in units of \(W\).
Widths are schematic.}
\end{cdpicture}

\hypertarget{path-junctions}{\textbf{Why the junctions occur in order.}}
At any fixed time two path columns differ by an even integer. In one
step this difference changes by at most two. Hence two paths that
exchange order must meet at a vertex. A left-to-right crossing starts
to the left of the central path and ends to the right of the
outer path in \([4S-1,4S]\). At the central path the crossing is
still left of that outer path. Follow the central path to the first
junction, the crossing to the second, and the outer path thereafter. The argument to the left is symmetric.

\textbf{Keeping the gap open.}
To keep the groups apart after \(E_s\), impose five more tests.
\begin{itemize}
 \setlength{\itemsep}{0pt}
 \item In each of \([-4S,-4S+1]\) and \([4S-1,4S]\), a vertical
 crossing from \(s-2H\) to \(s+H\).
 \item In \([4S,4S+1]\), no rightward crossing during those \(3H\) rows.
 \item In \([-2S,-2S+1]\) and \([2S-1,2S]\), no crossing toward
 the center between \(s\) and \(s+H\).
\end{itemize}
For the two vertical tests use the outer boundaries at \(\pm4S\)
to align the rectangles, reflecting the right one. The three
horizontal tests start at even multiples of \(W\) relative to \(X\).
Since \(H\) is even, all these choices match the bottom parity.
The five events have joint conditional probability at least \(\rho^5\)
given \(E_s\).
Indeed, first fix \(\mathcal F_{s-2H}\), hence \(X\).
By Harris's inequality the probability of the increasing tests together
with the two vertical crossings is at least \(\rho^2\) times the probability
of the increasing tests alone.
The empty interval and the three forbidden crossings use bonds
disjoint from the increasing tests. Harris's inequality on these
decreasing events supplies three more factors of \(\rho\).
At the outer right boundary the two strips share a column but no
internal bond. Integrate over the past to obtain the bound.

For \(u\ge s\) let \(Y_u\) be the right edge of the descendants of
\(S_s\cap(-\infty,X]\). By the \hyperlink{path-junctions}{junction argument}, both vertical paths are reached by \(s-H\).
The barriers then give, for every \(j=s+i\),
\[
 X-4SW\le Y_j\le X-(2S-1)W,\qquad
 X+(4S-1)W\le R_j\le X+(4S+1)W .
\]
Every reached site right of \(Y_j\) is at least \(X+(2S-1)W\).
Hence \(x=Y_j\) satisfies the gap and distance tests. Let \(B_j\) require
just these tests and a margin of \(Lw\) from both ends of
\([X-(4S+1)W,X]\). The tests use only the past, so
\(B_j\in\mathcal F_j\). Since \(Lw\le W\), the bounds on \(Y_j\)
give the required margin and \(\Prob(B_j\mid E_s)\ge\rho^5\).

\textbf{A short path from the left group.}
Condition only on \(E_s\). Clip \(Y_u\) to \([X-(4S+1)W,X]\) in
ordinary columns, obtaining \(Z_u\). Use the lower endpoint if the
group is empty. A positive increment requires a rightward excursion
from the earlier edge. By the \hyperlink{crossing-tools}{strip bound},
\[
 \E[(Z_{j+2h}-Z_j)^+\mid\mathcal F_j]
 \le w\sum_{m\ge0}(1-\rho)^m\le 2w/\rho .
\]
Summing signed increments over \(i\) leaves just
\(2h\) terms at each end. Hence for each \(s\)
\[
 \frac1H\sum_{i=0}^{H-1}\E[|Z_{j+2h}-Z_j|\mid E_s]
 \le Cw+2(4S+1)hW/H\le C_S w .
\]
Choose \(L\) large, then \(A_0\) so \(Lw\le W\). A retreat by \(Lw/2\)
costs at most \(2C_S/L\) on average. Otherwise on \(B_j\) a path
attaining \(Y_{j+2h}\) realizes \(P_{Y_j}\) or crosses a side strip
of width at least \(Lw/2\) in \(2h\) rows. Given \(\mathcal F_j\)
the two crossing probabilities sum to at most \(Ce^{-cL}\).
Indeed, a path starting at or left of \(Y_j\) and exiting on the right
crosses the right strip. One exiting on the left must cross the left
strip on its way back to within \(Lw/2\) of \(Y_j\).
Consequently, for \(L\) sufficiently large,
\[
 \frac1H\sum_i\E[\mathbf1_{B_j}\Prob(P_{Y_j}^c\mid\mathcal F_j)\mid E_s]
 \le 2C_S/L+Ce^{-cL}\le\rho^5/8.
\]
For good \(s\), admissibility and \(B_j\) together give at least
\(\rho^5/2\) on this conditional average. Markov's inequality removes
at most \(\rho^5/4\) for failure of the survival test. Finally
\(\overline{\mathbf1_{\{s\ {\rm good}\}}\Prob(\mathcal A_s)}\ge7/8-1/4\ge1/2\).
Thus the unconditional average probability of qualification is at least
\(\eta=q_{4S}c_{8S}^2\rho^5/8\).

\cdsubsection{Effect of revealing a block of rows}
\label{sec:block-effect}
\hypertarget{block-effect}{Fix an admissible row} and a qualifying \(x\).
Throughout this step probabilities and expectations condition on
\(\mathcal F_j\). The comparison processes
start at time \(t\) and use the same bonds after \(t\).
Take \(K>4L\) a large multiple of four, then enlarge \(A_0\) so that
\(20Kw\le W\). Write \(a_r=x+rKw\).
The right-hand group may hide the effect of changing the bonds
near \(x\). We will first arrange for that group to die out and then
compare two possible positions of the left group.
More precisely, we construct a decreasing event \(D_x\) on the next \(h\) rows, of probability
bounded below uniformly in \(h,H,n\), such that
\[
  \E R_n-\E[R_n\mid D_x]\ge c w .
\]

\textbf{Suppressing the left group.}
For the two extinction events below require that no path from the
specified interval survives to the indicated row or leaves its enlarged
interval by then. Test each path only up to its first exit. The
\hyperlink{crossing-tools}{local extinction construction} forces both conditions.

For \(D_x\) start from \([a_{-2}-2w,x]\), stop at \(t=j+h\), and
enlarge by \(3w\) on each side. Forbid a rightward crossing from
\(a_{-2}-2w\) to \(a_{-2}\) in those rows. Harris's inequality gives
\(\Prob(D_x)\ge d_K>0\). All bond sources lie in \([a_{-2}-5w,x+3w]\).
For \(C_x\) start from \([x+GW,x+bW]\), stop at \(j+H\), and enlarge
by \(2W\) on each side. Then \(\Prob(C_x)\ge q_b>0\). All bond sources
are at or right of \(x+(G-2)W\), so \(C_x\) is independent of \(D_x\).

Compare the three filled half-lines starting at time \(t\), with final edges
\[
  V^-=R_k^{a_{-2}},\qquad U=R_k^{a_3},\qquad V=R_k^{a_4}.
\]
On \(D_x\), all descendants at \(t\) from sites at or left of \(x\)
lie at or left of \(a_{-2}\). On \(C_x\), the other sites in \(S_j\) have no
descendants at \(n\). Hence \(R_n\le V^-\) on \(D_x\cap C_x\).

Condition on all bonds
outside the support of \(D_x\), fixing \(C_x,V^-\). An increasing
variable has conditional mean no larger on \(D_x\), by Harris's
inequality. Apply this to \(R_n\) off \(C_x\) and to
\(\min(R_n,V^-)\) on \(C_x\). Since \(D_x\) is independent of
the outside bonds, averaging gives
\[
  \E R_n-\E[R_n\mid D_x]\ge
       \E\big[\mathbf1_{C_x}(R_n-V^-)^+\big].
\]

\textbf{Connecting to the comparison paths.}
Let \(Q\) be the event of a left-to-right crossing of \([a_{-1/2},a_6]\)
between \(t\) and \(t+h\). Then \(\Prob(Q)\ge c_K>0\).
Let \(Y\) be the rightmost final descendant of \((a_3,a_4]\) at \(t\)
using paths confined to \([a_2,a_5]\) for their first \(h\) steps,
with \(Y=-\infty\) if none survive. On \(P_x\cap Q\),
\(R_n\ge Y\). Indeed, a crossing witnessing \(Q\) meets a path witnessing \(P_x\)
before each comparison path, so one can follow the oriented edges
through both junctions. The vertical paths stay in disjoint strips, as required by the
\hyperlink{path-junctions}{junction argument}.

\begin{cdpicture}
\begin{tikzpicture}[x=1.65cm,y=1.16cm,font=\small]
  \fill[black!7] (-.22,-.5) rectangle (.22,2.5);
  \fill[blue!6] (2,1) rectangle (5,2.5);
  \foreach \y/\lab in {-.5/j,1/t,2.5/{t+h}}{
    \draw[black!40] (-.5,\y)--(6,\y);
    \node[left] at (-.58,\y) {\(\lab\)};
  }
  \draw[black!65,densely dashed] (2,1)--(2,2.5) (5,1)--(5,2.5);
  \node[below] at (2,1) {\(a_2\)};
  \node[below] at (5,1) {\(a_5\)};
  \draw[very thick,blue!60!black] (3,1)--(4,1);
  \draw[very thick,black] (-.1,-.5)--(.10,.25)--(-.07,1)--(0,1.32)--(.13,1.89)--(-.06,2.5);
  \draw[very thick,blue!60!black] (3.7,1)--(3.32,1.5)--(3.60,2.02)--(3.36,2.5);
  \draw[very thick,teal!65!black,->] (-.5,1.14)--(0,1.32)--(1.4,1.61)--(3.60,2.02)--(4.8,2.13)--(6,2.42);
  \fill (0,1.32) circle (2.3pt) (3.60,2.02) circle (2.3pt);
  \node[right] at (.25,.23) {path from the left group};
  \node[above,teal!55!black] at (1.3,1.65) {\(Q\)};
  \node[below] at (3.5,1) {\((a_3,a_4]\)};
  \node[above] at (0,2.5) {\(x\)};
  \node[above] at (2,2.5) {\(a_2\)};
  \node[above] at (5,2.5) {\(a_5\)};
  \node[above,blue!60!black] at (3.36,2.5) {to \(Y\)};
\end{tikzpicture}

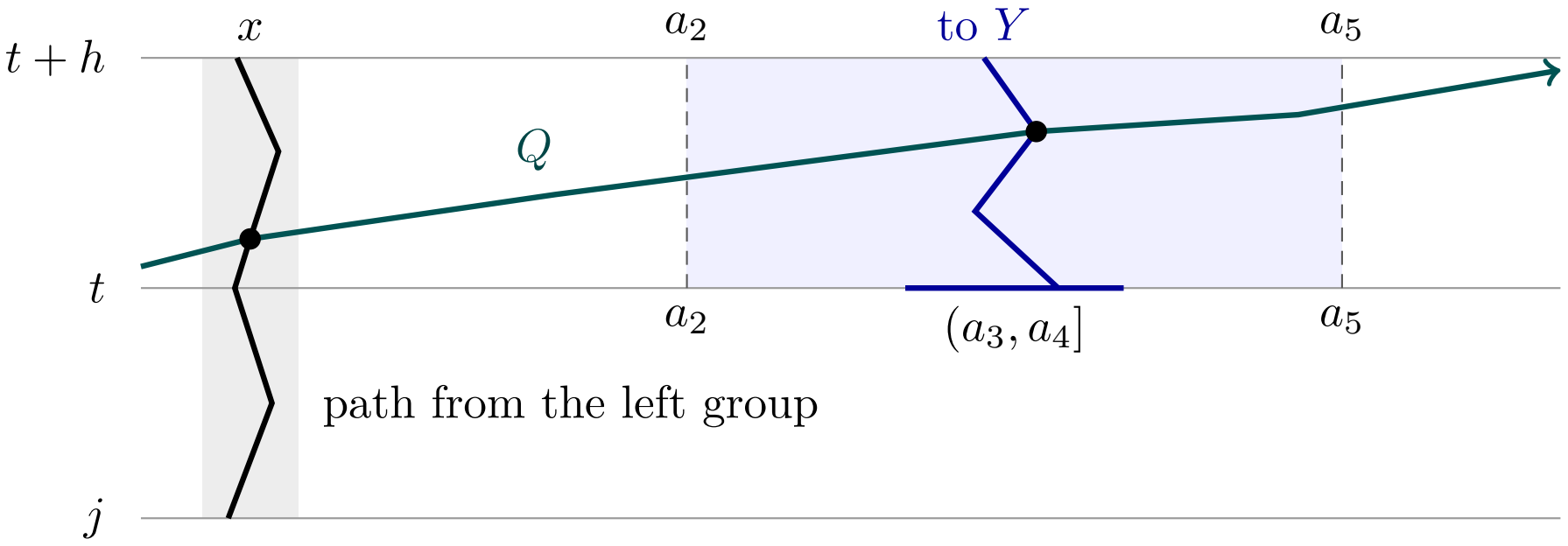
\cdCaption{Time increases upward. The path from the left group meets the
crossing \(Q\) before the crossing reaches the comparison path between
the dashed lines at \(a_2\) and \(a_5\). The dots mark the two junctions.}
\end{cdpicture}

\textbf{Separating the regions used for conditioning.}
Let \(B_-\) require that paths from the half-line ending at \(a_{-2}\)
at \(t\) stay strictly left of \(a_{-1}\) for \(h\) steps. Now condition
on all bonds outside \([a_{-1/2},a_6]\times[j,t+h]\).
Both \(C_x\) and \(B_-\) are determined. On \(B_-\), so is \(V^-\). The reached set at \(t+h\) is determined to the
left, and all later bonds are fixed. Inside the rectangle
\(P_x,Q\) and \((Y-V^-)^+\) on \(B_-\) are increasing.
Both crossing events use only inside bonds.
Harris's inequality therefore gives
\[
 \E[\mathbf1_{C_x}(R_n-V^-)^+]
 \ge \E[\mathbf1_{C_x\cap B_-\cap P_x\cap Q}(Y-V^-)^+]
 \ge \tfrac12 c_K\,\E[\mathbf1_{C_x\cap B_-}(Y-V^-)^+].
\]
Here \((-\infty-V^-)^+=0\). The restriction to \(B_-\) matters because
\(V^-\) itself can increase when a bond opens. Without the restriction
the difference of the two final positions need not be increasing.

\textbf{Separating the truncated gains from extinction on the right.}
Put \(\Delta=V-U\). For each site \(z\in(a_3,a_4]\) of the row
parity use the cutoff event \(B_z\) from the
\hyperlink{discard-gain}{estimate at scale \(H\)}. Define
\[
 D^*=\sum_{a_3<z\le a_4}
 (R_k^z-R_k^{z-2})\mathbf1_{B_z}.
\]
There are \(Kw/2\) summands with individual means at least one.
Since each gain is nonnegative, telescoping gives
\(0\le D^*\le\Delta\) and \(\E D^*\ge Kw/2\).

Let \(B_+\) require all paths from \((a_3,a_4]\) at \(t\) to stay in
\([a_2,a_5]\) for \(h\) steps. On \(B_+\), \(V=\max(U,Y)\), so
\((Y-V^-)^+\ge\Delta\). Put \(F=(B_-\cap B_+)^c\).
This event uses just the first \(h\) rows after \(t\) and has probability
at most \(Ce^{-cK}\) by the horizontal tails. For large \(K\) the
\hyperlink{discard-gain}{discarded-gain bound} at scale \(h\) gives
\[
 \E[D^*\mathbf1_F]\le\E[\Delta\mathbf1_F]
 \le Kw\,Ce^{-cK}+2\E|R_h|+d_{h,k}\le Kw/4 .
\]

The pair \((D^*,\mathbf1_F)\) is independent of
\(C_x\) given \(\mathcal F_j\). Test \(B_z\) up to the first hit of
\(z+MW\). Off \(B_z\) the \(z\)-term of \(D^*\) vanishes. On \(B_z\) both reached
sets at \(t+H\) can be computed to the left of that cutoff.
The unrestricted continuation uses only later bonds. Testing \(F\)
stops at the first exit, so needs no bonds farther right than \(a_5+1\)
in the first \(h\) rows. Both \(a_4+MW\) and \(a_5+1\) are left of
\(x+(G-2)W\), and \(C_x\) ends at \(j+H\le t+H\).
Therefore
\[
 \E[\mathbf1_{C_x\cap B_-}(Y-V^-)^+]
 \ge \E[\mathbf1_{C_x}D^*\mathbf1_{F^c}]
 = \Prob(C_x)\,\E[D^*\mathbf1_{F^c}]
 \ge q_b Kw/4 .
\]
\hypertarget{cut-decrease}{The conditional mean decrease is at least \(c_K q_b Kw/8\).}
In particular \(K\) need not absorb a factor \(1/q_b\).

\begin{minipage}{\linewidth}
\textit{Which bonds determine the tests?}
The choice of \(x\) used the conditional probability of \(P_x\).
Conditioning on the occurrence of \(P_x\) would have changed the
law of the next block. The table lists sufficient sets of bonds
by the row and column \(u\) of their lower endpoints. An exit test stops
at the first exit and a hitting test at the first hit. For a confined
path both endpoints of every bond must stay in the strip.
\begin{center}
\small
\begin{tabular}{@{}llll@{}}
\hline
Event & Rows & Columns & Test or stopping rule\\
\hline
\(B_j\)& below \(j\)& all & Gap, distance, and margin\\
\(P_x\)& \([j,t+h)\)& \([x-Lw,x+Lw]\)& Confined path\\
\(D_x\)& \([j,t)\)& \([a_{-2}-5w,x+3w]\)& Exit and crossing\\
\(C_x\)& \([j,j+H)\)& \([x+(G-2)W,x+(b+2)W]\)& Exit\\
\(Q\)& \([t,t+h)\)& \([a_{-1/2},a_6]\)& Confined crossing\\
\(B_-\)& \([t,t+h)\)& \(u<a_{-1}\)& Hit \(a_{-1}\)\\
\(B_+\)& \([t,t+h)\)& \([a_2,a_5]\)& Exit\\
\(B_z\)& \([t,t+H)\)& \(u<z+MW\)& Hit \(z+MW\)\\
\hline
\end{tabular}
\end{center}
Fixing the bonds outside the support of \(D_x\) determines \(C_x\)
and \(V^-\). Fixing the bonds outside \([a_{-1/2},a_6]\times[j,t+h]\)
determines \(C_x\) and \(B_-\). On \(B_-\) those bonds determine \(V^-\)
as well. The cutoffs in \(B_z\) keep the truncated gains independent
of \(C_x\).
\end{minipage}

\textbf{Order of choice of the constants.}
Choose \(C_0\) and \(M\) first, then \(S\), fixing \(G,b\). Choose
\(L\) from the conditional clipping estimate, then \(K\) from the
last loss estimate. Finally take \(A_0\) large enough for \(20Kw\le W\)
by Section~\ref{sec:compare-scales}. All lower bounds are now fixed
independently of \(h,H,n\).

\cdsubsection{Summing and iterating}
\label{sec:iterate-blocks}
Choose dyadic \(H\)'s between \(A_0h\) and \(n/32\) with a fixed
successive ratio large enough that consecutive widths increase by a
factor greater than \(2b+2\), as permitted by the lower
scale comparison. There are at least \(c\log(n/h)\) choices once
\(n/h\) is sufficiently large. For each \(H\),
Section~\ref{sec:surviving-gap} gives a qualifying site on at least
\(cn\) admissible rows in expectation, since each \(j\) occurs in at
most \(H\) pairs \((s,i)\).

On each admissible row choose the rightmost qualifying site for each
scale, if one exists. For fixed \(j,H,x\), let \(A\in\mathcal F_j\)
mean that \(x\) was selected. Split \(A\) further according to the
reached sites in \([x-Lw,x]\), so each part fixes the starting set
for \(P_x\). For each part, still called \(A\), put
\[
 p_D=\Prob(D_x),\quad Z=\mathbf1_A(\mathbf1_{D_x}-p_D),\quad
 u=\Prob(A\cap D_x)=p_D\Prob(A).
\]
The cut uses only fresh bonds, so \(\E[Z\mid\mathcal F_j]=0\) and
\(\Var Z=(1-p_D)u\). Integrating the mean decrease in
Section~\ref{sec:block-effect} over \(A\) gives
\(\operatorname{Cov}(R_n,Z)\le-\delta u\) with \(\delta=cw_h\).

\textbf{Why the overlap costs only \(h\).}
Group starting rows by their remainder modulo \(h\). In one group
the tests on different rows are orthogonal, since the earlier test is
known before the later block starts. On a common row either the
selection events are disjoint or the cuts use disjoint bonds. Indeed
the distance bands \([W,bW]\) are separated and \(20Kw\le W\).
For cuts on disjoint bonds, conditioning on \(\mathcal F_j\) gives orthogonality.

For a finite collection in one group, expand the square to get
\[
 0\le\Var\Big(R_n+\delta\sum Z\Big)
 \le v_n-\delta^2\sum u.
\]
Exhaust the countably many sites and sum over the \(h\) groups.
Since \(p_D\ge d_K\), each selected row and scale contributes at least
\(d_K\delta^2\) times its selection probability. Hence
\(c n w_h^2\log(n/h)\le h v_n\le C h w_n^2\), giving
\eqref{eq:width-iteration}.

\textbf{Iteration from an arbitrary scale.}
Take a power of two \(A>2\) with \(c\log A\ge 2\) in
\eqref{eq:width-iteration}. For every sufficiently large dyadic \(h\),
iteration from that \(h\) gives
\[
 \frac{w_{A^i h}^2}{w_h^2}\ge (2A)^i=(A^i)^{1+\varepsilon},
 \qquad \varepsilon=\log_A2>0 .
\]
For arbitrary \(n\ge h\), let \(h',n'\) be the largest powers of two at most
\(h,n\), respectively. Take \(i\) maximal with \(A^i h'\le n'\).
Then \(A^i>n/(Ah)\), since the next dyadic scale \(A^{i+1}h'\) exceeds \(n\).
Section~\ref{sec:compare-scales} gives \(w_{A^i h'}\le C w_{n'}\).

To pass to variances one can use
\href{https://arxiv.org/pdf/1610.10018\#page=16}{Proposition~4.1(ii)}.
Indeed \(w_h\le Cw_{h'}\) since \(h/h'<2\), and
\(w_{n'}\le C w_n\) by the same scale comparison.
Thus \(w_n^2/w_h^2\ge c(n/h)^{1+\varepsilon}\).
The bounds \(v_r\asymp w_r^2\) and \(w_r\le Cr^{1-\gamma}\)
now give the variance ratio and both exponent bounds.
The proof of Theorem~\ref{thm:block} is complete. \hfill\(\square\)

\MakeLinkTarget*{critical-power-bound}%
\cdsubsection{Proof of Theorem~\ref{thm:critical}}
Fix a sufficiently large \(h\) in Theorem~\ref{thm:block}.
Since \(v_h>0\) and \(v_n\le C w_n^2\), it follows that
\(w_n\ge c n^{(1+\varepsilon)/2}\) for all large \(n\).
The choice \(\varepsilon=\log_A2\) belongs to \((0,1)\)
and depends only on critical oriented bond percolation. We will show
\[
  0<\Phi(t)\le C |t|^{2/(1-\varepsilon)}
  \qquad(0<|t|\text{ sufficiently small}).
\]
Indeed, for a sufficiently small constant \(a>0\), the choice
\(n=\lfloor a |t|^{-2/(1-\varepsilon)}\rfloor\) gives
\[
 w_n/n\ge c n^{-(1-\varepsilon)/2}
 \ge c a^{-(1-\varepsilon)/2}|t|\ge |t| .
\]
By Lemma~\ref{lem:tilt}, \(\Phi(t)\le C/n\). Marchand's theorem
gives strict positivity for \(0<|t|<1\).
Taking \(\delta=2\varepsilon/(1-\varepsilon)\) proves
Theorem~\ref{thm:critical}. \hfill\(\square\)

\clearpage
\cdsection{How the edge law determines the order of contact}
\label{sec:contact-order}

Fix the mass at one at the critical probability. The support
above one may start a positive distance from one or accumulate
at one. The order of contact depends on the probability of a small
positive excess cost. We first identify a scale using only the
bonds of time one. We then compare the gap to the cost of
crossing a rectangle at that scale.

\subsection{The normal gap and the height of a crossing}
Write \(h(s)\) for the normal gap at tangential distance \(s\)
from \((1/2,1/2)\) along the supporting line. By symmetry take \(t>0\).
At the boundary point \(u(1+t,1-t)\) put
\[
 u=\frac{1}{2+\Phi(t)},\qquad h=\frac{u\Phi(t)}{\sqrt2},\qquad
 r=\sqrt2\,s=2ut=t(1-\sqrt2\,h).
\]
The map \(t\mapsto 2t/(2+\Phi(t))\) is strictly increasing near zero.
Indeed, for \(t_2>t_1>0\) the difference
\(t_2(2+\Phi(t_1))-t_1(2+\Phi(t_2))\) is at least
\((2-Ct_1)(t_2-t_1)\) by the Lipschitz bound on \(\Phi\). Since \(|t-r|=\sqrt2\,t h\),
the same bound gives \(|\Phi(t)-\Phi(r)|=o(h)\). Thus
\begin{equation}\label{eq:contact-convert}
 h(s)\sim\frac{\Phi(\sqrt2\,s)}{2\sqrt2}\qquad(s\downarrow0).
\end{equation}
The relative error matters when the gap decreases faster than every power.

\textbf{The height for a given slope.}
For a slope \(0<r<1\) put
\[
 b_m=\E R_m^+,\qquad
 \mathcal N(r)=\min\{m\in\{2,4,8,\ldots\}: b_m/m\le r\}.
\]
Each \(b_m\) is positive and uses only finitely many bonds. A path
from the initial half-line to a positive column at level \(m\)
stays in \([-m,m]\) until then. The \textbf{conditional quantile} of the
extra cost on a closed bond is
\[
 Q(z)=\inf\{a\ge0:\Prob(\tau_e-1\le a\mid\tau_e>1)\ge z\}
 \qquad(0<z<1).
\]
Each \(Q(z)\) is finite and positive.

By Sections~\ref{sec:spread} and~\ref{sec:compare-scales},
\(b_m\asymp w_m\asymp\sqrt{v_m}\) and \(b_m/m\to0\).
Hence \(n=\mathcal N(r)\to\infty\) as \(r\downarrow0\).
Comparing \(n\) with the preceding dyadic height gives
\begin{equation}\label{eq:contact-height}
 r\asymp w_n/n,\qquad \log(1/r)\asymp\log n,\qquad
 \mathcal N(c_0 r)\asymp n\quad(c_0>0\text{ fixed}).
\end{equation}
Indeed, for \(M\ge m\) sufficiently large the ratio of \(w_M/M\)
to \(w_m/m\) lies between \(c(m/M)^{1-\delta_1}\) and
\(C(m/M)^{\delta_2}\), with \(0<\delta_1,\delta_2<1\).
Comparable slopes therefore require comparable heights. In particular,
\(\mathcal N(b_m/m)\asymp m\), even for nondyadic \(m\).

\begin{theorem}[Cost at the critical width]\label{thm:contact-order}
Let \(p=\vec p_c\) and \(\E\tau_e<\infty\), with \(\tau_e\ge1\).
There is a universal \(0<\beta<1\) such that for all sufficiently
small \(r>0\) and \(n=\mathcal N(r)\),
\begin{equation}\label{eq:contact-quantiles}
 c\min\{1,Q(1/n)\}\ \le\ n\Phi(r)\ \le\ C Q(n^{-\beta}).
\end{equation}
In particular, if the support of the law has a gap above one, then
\(h(s)\asymp 1/\mathcal N(s)\). If the support accumulates at one
from above, then \(h(s)=o(1/\mathcal N(s))\).
\end{theorem}

\begin{proof}
\textbf{A lower bound that allows backward steps.}
Fix a large integer \(L\). Take \(m=A n\) with \(A\) a sufficiently
large fixed power of two that \(r\ge64L w_m/m\), using
\eqref{eq:contact-height} and the scale comparison. Put \(W=Lw_m\)
and \(a=\min\{1,Q(1/n)\}\). Call a bond \textbf{cheap} if \(\tau_e-1<a\).
The strict inequality gives
\(p\le p':=\Prob(\tau_e-1<a)\le p+(1-p)/n\), even for atoms of the law.

A rightward oriented crossing of a strip of width \(W\) within any
fixed window of \(2m\) levels has probability at most \(Ce^{-cL}\)
at \(p\), by the \hyperlink{crossing-tools}{strip estimate}.
The same probability at \(p'\) can be made less than any prescribed
\(\eta>0\) by taking \(L\) large and then \(n\) large. Indeed, the
density of the product law at \(p'\) relative to that at \(p\)
on the rectangle has second moment
\[
 \left(1+\frac{(p'-p)^2}{p(1-p)}\right)^{O(Wm)}=1+o(1),
\]
since \(w_m=o(m)\) and \(A,L\) are fixed. Apply Cauchy--Schwarz
to the crossing indicator times the density.

Fix \(r\) and send the level \(H\) to infinity. Choose a column \(x_H\)
nearest \(rH\) of the same parity as \(H\), and put \(k=\lfloor x_H/W\rfloor\).
Eventually \(H/m\le k/16\). Consider any path from the origin to
\((X,N)=(x_H,H)\) of cost less than \(H+ak/4\). Its length in bonds
is at most \(H+ak/4\). Its excess over \(H\) is a sum of nonnegative
terms, \(\tau_e-1\) on upward steps and \(\tau_e+1\ge2\) on downward steps.

For \(0\le i<k\), stop at the first hit of column \((i+1)W\) and
look back to the last visit to \(iW\) before that hit. The resulting
pieces are ordered along the path, disjoint in step indices, and
confined to their respective strips. Fewer than \(k/4\) pieces have
excess at least \(a\). At most \((H+ak/4)/m\le k/4\) have more than
\(m\) steps. Hence at least \(k/2\) pieces are oriented crossings
of cheap bonds in windows \([j_i m,(j_i+2)m]\), where \(j_i\) is
the floor of the starting level of the piece divided by \(m\).

The windows are chosen by the path. To count the choices, observe that
\[
 |j_0|+\sum_{i=1}^{k-1}|j_i-j_{i-1}|
 \le k+(H+ak/4)/m\le2k .
\]
Choosing the signs and the absolute increments gives at most
\(2^k\binom{3k}{k}\le16^k\) lists. For each fixed list the strip
events are independent since every bond changes column. A union bound
over lists and subsets of strips gives probability at most
\((32\sqrt\eta)^k\). Choose \(\eta<32^{-2}\).
As \(H\to\infty\), the expected time divided by \(H\) tends to
\(1+\Phi(r)/2\), by the definition of \(\mu\) and approximation by
rational slopes (changing endpoints costs at most \(\E\tau_e\) times
their lattice distance in expectation). Every path costs at least \(H\).
Thus \(\Phi(r)/2\ge ar/(4W)\ge16a/m\), proving the lower bound.

\medskip
\textbf{Making crossings inexpensive with high probability.}
For the upper bound take \(m=n/A\), with a fixed power of two \(A\)
large enough that \(w_m/m\ge r\). Write \(w=w_m\). Consider a vertical
crossing of a \(w\times3m\) rectangle or a horizontal crossing of a
\(5w\times m\) rectangle. In both cases the indicator \(f\) of an
open crossing has mean at least \(c_0>0\) by the
\hyperlink{origin-crossings}{box-crossing property} and the
\hyperlink{long-crossing}{longer crossing argument}.
We show that for each \(\zeta>0\) there is a fixed \(B<\infty\) such
that with probability at least \(1-\zeta\) there is an oriented
crossing with
\begin{equation}\label{eq:contact-cheap}
 \sum_{e\text{ crossed}}(\tau_e-1)\le B Q(n^{-\beta}).
\end{equation}

To decide \(f\), choose a uniformly random intermediate row for the vertical
crossing or a uniform intermediate column for the horizontal one.
Explore from every vertex on the line, both along and against the
orientation, within the rectangle. The explored open bonds determine
whether some vertex on the line connects to the two sides in the
required directions. Every crossing visits such a vertex.
The largest probability \(\Delta\) of inspecting any particular bond
is at most \(C m^{-\gamma}\) for some universal \(\gamma>0\).
Indeed, let \(l=\lfloor\sqrt{\min(w,m)}\rfloor\). The line has
probability at most \(C(l+2)/\min(w,m)\) of passing within \(l+2\)
rows or columns of that bond. Otherwise inspection requires an open
path of length at least \(l\) from an endpoint in one time direction.
By time reversal and
\href{https://arxiv.org/pdf/1610.10018\#page=3}{Theorem~1.1 of
Duminil-Copin, Tassion, and Teixeira}~\cite{DCTT},
this probability decays at least as a power of \(l\).
Section~\ref{sec:compare-scales} gives \(w\ge c m^{\delta_1}\).

Here is the
\href{https://arxiv.org/pdf/math/0504586\#page=6}{Schramm--Steif
argument (Theorem~1.8)}~\cite{SS} for these Bernoulli
variables. Expand \(f\) in products of the centered, variance-one
bond indicators. Let \(g_k\) be the sum of the terms with \(k\)
factors. Let \(\mathcal H\) record the line and the ordered list
of inspected bonds with their values. Fix the order of inspection
when several bonds are eligible. The next choice and the decision
to stop depend only on the recorded information. Every assignment
to the remaining bonds therefore gives the same history. Conditional
on \(\mathcal H\), their indicators retain their product law.
In \(g_k\) all degree-\(k\) terms avoiding the inspected set
retain their coefficients. Every other term has smaller remaining
degree. By orthogonality and a union bound over the \(k\) factors,
\[
 \E\Var(g_k\mid\mathcal H)\ge(1-k\Delta)\|g_k\|_2^2 .
\]
Since \(f\) is determined by the history,
\(\|g_k\|_2^2=\E[f\,\E(g_k\mid\mathcal H)]
\le\|f\|_2\sqrt{k\Delta}\,\|g_k\|_2\).

Independently mark each bond with probability \(z=n^{-\beta}\),
where \(0<\beta<\min(1,\gamma/2)\). Let \(P_z\) be the conditional
probability of an open crossing given the marks and the indicators
of all unmarked bonds. Averaging over the marked indicators erases
precisely the terms that contain one of them. Thus
\[
 \Var P_z=\sum_{k\ge1}(1-z)^k\|g_k\|_2^2
 \le \Delta\sum_{k\ge1}k(1-z)^k\le\Delta/z^2=o(1).
\]
With probability tending to one, \(P_z\ge c_0/2\). In that case
delete the unmarked closed bonds. The unmarked bonds left are open,
and the marked indicators are still independent. The
\hyperlink{diag-cuts}{disjoint cuts argument} in the remaining graph
bounds the conditional probability that every crossing needs more
than \(B\) closed bonds by \((1-c_0/2)^{B+1}\) for integer \(B\ge0\).
Each cut in that argument consists entirely of marked bonds.

To realize the edge times, give each closed bond excess \(Q(U)\)
using independent uniforms on \((0,z)\) for marked bonds and on
\((z,1)\) for the others. Mixing over each mark gives a uniform
variable on \((0,1)\), so the times have the required independent law.
Every retained closed bond costs at most \(Q(z)\) extra.
Choosing \(B\) large and then \(n\) large proves \eqref{eq:contact-cheap}.

\medskip
\textbf{Joining the crossings without paying for failures.}
Index rectangles by sites \((i,j)\in\Z^2\) with successors
\((i+1,j)\) and \((i+1,j+1)\). At each site translate
\[
 [0,w]\times[0,3m],\qquad [0,5w]\times[2m,3m]
 \quad\text{by}\quad (2(i+j)w,2im).
\]
The translations preserve parity. Call the site \textbf{good} if
\eqref{eq:contact-cheap} holds for a vertical crossing of the first
rectangle and a horizontal crossing of the second. Its failure probability is at most
\(2\zeta\). Sites of each fixed color \((i\bmod3,j\bmod4)\) depend
on disjoint sets of bonds. In the common band of \(m\) levels the
horizontal crossing can join the current vertical crossing to that
of either successor. Indeed, it meets the former before its first
visit to the successor's strip and then meets the latter on the way
across that strip. Intersections are vertices by parity.

For small enough \(\zeta\) the origin starts an infinite path of good
sites with positive probability. To see this, use coordinates \((i-j,j)\)
so that steps go east or north. If the origin is good but no infinite
path starts there, the set of reachable good sites is finite by finite
branching. Draw positively oriented unit squares centered on these sites
and cancel opposite common sides. The remaining directed edges decompose
into simple cycles. Their total winding number about the origin is one,
so some cycle surrounds it. Along a cycle of length \(l\), half the edges
have outward normal east or north, by closure. Each has a reachable site
on the inside of the corresponding square and a bad successor across
the edge. Each bad successor accounts for at most two such edges.
At least \(l/48\) distinct bad sites have the same color. The geometry
of the cycle specifies these sites, choosing a most frequent color by
a fixed rule. There are at most \(C l^2 4^l\) possible cycles, since a
starting vertex lies within distance \(l\) of the origin. The probability
of failure is at most
\[
 2\zeta+\sum_{l\ge4} C l^2 4^l(2\zeta)^{l/48}<1
\]
for sufficiently small \(\zeta\).

Along \(M\) transitions, follow the crossings from the bottom of the
initial rectangle to the top of the final one. The level difference
is \(H=(2M+3)m\), the column difference is at least \(2Mw-w\), and
the excess is at most \((2M+1)B Q(z)\). To compare the random endpoints
with \(\mu\), use
\href{https://arxiv.org/pdf/1406.3105\#page=4}{Damron and Kubota,
Theorem~2.1}~\cite{DK}.
\hypertarget{contact-dk}{Assumption (A1)} holds because
\(\E\min(\tau_1,\tau_2)^2\le\E(\tau_1\tau_2)=(\E\tau_e)^2<\infty\)
for independent copies. Assumption (A2) holds because the times
are at least one and hence have no atom at zero.
For fixed \(m\) there are \(O_m(M)\)
possible endpoint pairs at lattice distance \(H\).
For each fixed \(\xi>0\) the probability that any such passage time
is below its time constant by \(\xi H\) is at most
\(C_m M e^{-c\xi^2 H}\), since the mean is at least the time constant
of the displacement. Hence for large \(M\) there is a realization
with the joined crossings and no such shortfall. By evenness and
convexity of \(\Phi\),
\[
 \frac12\Phi\left(\frac{2Mw-w}{H}\right)
 \le \xi+\frac{(2M+1)B Q(z)}{H}.
\]
Let \(M\to\infty\) and then \(\xi\downarrow0\).
Since \(r\le w/m\), we obtain \(\Phi(r)\le 2B Q(z)/m\).
Together with the lower bound this gives \eqref{eq:contact-quantiles}.
The two conclusions for
\(h\) follow from \eqref{eq:contact-convert} and \eqref{eq:contact-height}
according as \(Q(0+)>0\) or \(Q(0+)=0\).
\end{proof}

\subsection{Power laws for the normal gap}
Theorem~\ref{thm:contact-order} gives matching bounds whenever
\(Q(z^\beta)\asymp Q(z)\) near zero. In that case
\[
 h(s)\asymp Q(1/n)/n,\qquad n=\mathcal N(\sqrt2\,s).
\]
For example, \(Q(z)\asymp(\log(1/z))^{-a}\) with \(a>0\)
introduces exactly the factor \((\log n)^{-a}\) relative to a law
with a gap above one.

\begin{corollary}[Contact exponents]\label{cor:contact-exponents}
If \(\log Q(z)=o(\log(1/z))\) as \(z\downarrow0\), then
\[
 \liminf_{s\downarrow0}\frac{\log h(s)}{\log s}
   =\frac{2}{2-\alpha_*},\qquad
 \limsup_{s\downarrow0}\frac{\log h(s)}{\log s}
   =\frac{2}{2-\alpha^*}.
\]
For a law with a gap above one and \(0<\kappa<\infty\),
\[
 h(s)\asymp s^\kappa\quad\Longleftrightarrow\quad
 v_m\asymp m^{\,2-2/\kappa}.
\]
\end{corollary}

\begin{proof}
For \(n=\mathcal N(\sqrt2\,s)\), \eqref{eq:contact-quantiles} gives
\(\log(1/h(s))=(1+o(1))\log n\), while
\[
 \log(1/s)=\log n-\tfrac12\log v_n+O(1)
\]
by \eqref{eq:contact-height}. The denominator is bounded below by
a positive multiple of \(\log n\). Both extremal limits are attained
along sequences of such heights. Indeed, given any large \(m\),
take \(\sqrt2\,s=b_m/m\). Then \(n\asymp m\) and \(v_n\asymp v_m\)
by scale comparison. The choice of \(s\) therefore gives both identities.
For a law with a gap, use \(h(s)\asymp 1/n\) and
\(s\asymp\sqrt{v_n}/n\) in both directions, making the same choice
of \(s\) for the converse.
\end{proof}

Theorem~\ref{thm:block} places the lower and upper exponents strictly
between two and infinity.

\subsection{Faster decay and oscillating contact exponents}
In fact \(h(s)=o(s^k)\) for every \(k>0\) if and only if
\(Q(z)=o(z^k)\) for every \(k>0\). One implication follows from
the upper bound and \(\log(1/s)\asymp\log n\).
For the other, take \(\sqrt2\,s=b_m/m\) as above. The lower bound
implies \(Q(1/n)=o(m^{-k})\) for every \(k>0\).
As \(n\le C m\), taking \(m=\lfloor1/(Cz)\rfloor\) bounds
\(Q(z)\) by \(Q(1/n)\). For instance, give the bonds of time greater
than one the conditional excess \(\exp(-1/U)\) with \(U\) uniform
on \((0,1)\). The two boundaries then separate more slowly than
every power of the displacement, while touching only at the diagonal
in this quadrant.

\begin{corollary}[A bounded law without a contact exponent]\label{cor:contact-oscillation}
For some law supported in \([1,2]\) with mass \(\vec p_c\) at one,
\(\log h(s)/\log s\) has finite lower limit and infinite upper limit
at zero.
\end{corollary}

\begin{proof}
Start with \(0<z_1<1/2\) and set \(z_{j+1}=\exp(-1/z_j^2)\).
On the bonds of time greater than one use the conditional quantile
\[
 Q(z)=
 \begin{cases}
  1,&z_1<z<1,\\
  \exp(-1/z_j),&z_{j+1}<z\le z_j,\quad j\ge1 .
 \end{cases}
\]
Equivalently, use time \(1+Q(U)\) on these bonds with independent
uniform \(U\). Choose \(m\) within a factor two of either
\[
 z_j^{-2/\beta}\qquad\text{or}\qquad \exp(1/(2z_j^2)).
\]
Taking \(\sqrt2\,s=b_m/m\) gives \(n=\mathcal N(\sqrt2\,s)\asymp m\).
In both choices, for large \(j\),
\(z_{j+1}<1/n\le n^{-\beta}\le z_j\).
Both quantiles in \eqref{eq:contact-quantiles} therefore equal
\(\exp(-1/z_j)\), and
\[
 \log(1/h(s))=\log m+1/z_j+O(1),\qquad
 \log(1/s)\asymp\log m .
\]
The ratio diverges for the first choice and stays bounded for the second.
\end{proof}

\leavevmode\MakeLinkTarget*{contact-range}%
\textbf{How far can the exponent oscillate?}
Oscillation need not involve an unbounded exponent or a discrete
distribution of the excess. Write
\[
 \kappa_-=\frac{2}{2-\alpha_*},\qquad
 \kappa_+=\frac{2}{2-\alpha^*},\qquad k(s)=\frac{\log h(s)}{\log s}.
\]
The values \(\kappa_-\) and \(\kappa_+\) depend only on the
critical oriented bonds.

\begin{theorem}[Range of the contact exponents]\label{thm:contact-range}
Under the hypotheses of Theorem~\ref{thm:contact-order},
\[
 \liminf_{s\downarrow0} k(s)\ge\kappa_-,\qquad
 \limsup_{s\downarrow0} k(s)\ge\kappa_+ .
\]
For every \(H\in[\kappa_+,\infty]\) there is a law on \([1,2]\)
for which the set of subsequential limits of \(k(s)\) is exactly
\([\kappa_-,H]\) in the extended real line. Apart from the critical
atom at one, the law has a strictly positive \(C^\infty\) density on
\((1,2)\).
\end{theorem}

In particular, choosing \(H=\kappa_++1\) gives a single law with
distinct finite limiting extremes whether or not the critical
variance has an exponent.

\begin{proof}
Set \(n=\mathcal N(\sqrt2\,s)\). By the proof of
Corollary~\ref{cor:contact-exponents}, the lower and upper limits of
\(\log n/\log(1/s)\) are \(\kappa_-\) and \(\kappa_+\).
The upper bound in \eqref{eq:contact-quantiles} gives \(h(s)\le C/n\)
because \(Q(n^{-\beta})\) is bounded for large \(n\).
Taking logarithms and dividing by \(\log s<0\) gives both inequalities.

\textbf{Choosing the scales.}
Take \(m_j\to\infty\) with \(\log v_{m_j}/\log m_j\to\alpha_*\).
Pass to a subsequence so that \(u_j=2\log m_j\) satisfies
\(u_1\ge2\) and \(u_{j+1}\ge(j+1)^2u_j^2\).
Choose a smooth nondecreasing function \(\psi\) equal to zero on
\((-\infty,1]\) and one on \([2,\infty)\). For \(u\ge0\) put
\[
 B(u)=\sum_{j\ge1} u_j\psi(u/u_j),\qquad
 A(u)=\sqrt{1+u}-1,\qquad F_a(u)=A(u)+aB(u)\quad(a\ge0).
\]
The sum is locally finite and \(0\le B(u)\le2u\) by geometric growth.
Use the conditional quantile
\[
 Q_a(e^{-u})=\exp(-F_a(u)).
\]
It maps \((0,1)\) smoothly onto \((0,1)\) with positive derivative.
Thus \(1+Q_a(U)\) for a uniform \(U\) on \((0,1)\) has the required
conditional density. Write \(h_a,\Phi_a,k_a\) for the resulting
quantities. By \eqref{eq:contact-convert} and \eqref{eq:contact-quantiles},
\[
 \log n+F_a(\beta\log n)-O_a(1)
 \le \log(1/h_a(s))\le \log n+F_a(\log n)+O_a(1).
\]

At \(\sqrt2\,s=b_{m_j}/m_j\) the height satisfies \(\log n=u_j/2+O(1)\).
The \(j\)-th summand has yet to contribute, so
\(F_a(\log n)=O_a(\sqrt{u_j}+u_{j-1})=o(u_j)\).
Consequently \(\liminf k_a(s)=\kappa_-\) for every \(a\).
Next take \(m=\lceil\exp(3u_j/\beta)\rceil\) and
\(\sqrt2\,s=b_m/m\). Now \(\beta\log n=3u_j+O(1)\) and the
\(j\)-th summand contributes \(u_j\) even at the smaller argument.
Hence \(H(a)=\limsup_{s\downarrow0}k_a(s)\) satisfies
\[
 \max\{\kappa_+,(1+a\beta/3)\kappa_-\}
 \le H(a)\le(1+2a)\kappa_+ .
\]

\textbf{Prescribing the upper limit.}
The last bounds give \(H(0)=\kappa_+\), continuity at zero, and
unbounded growth. To prove continuity elsewhere, let \(0<a<b\)
and \(q=b/a\). Couple the laws with the same unit bonds and the
same independent uniforms on the remaining bonds. On each bond the
excesses \(X_a,X_b\) satisfy
\[
 X_a^q\le X_b\le X_a
\]
because \(F_a\le F_b\le qF_a\).
For rational \(0<r<1\) take \(N\) with \(Nr\) integral. Write
\(T_a,T_b\) for the times from zero to \(N(1+r,1-r)\), and put
\(D_b=T_b-2N\). A minimizing path for \(T_b\) has length
\(2N\le l\le4N\) by comparison with a directed path.
Both \(l-2N\) and the sum of its \(X_b\)'s are at most \(D_b\).
H\"older's inequality on this path gives
\[
 D_b\le T_a-2N\le D_b+(4N)^{1-1/q}D_b^{1/q}.
\]
Divide by \(N\) and take the limit through multiples of the
denominator of \(r\). Since \(0\le\Phi_b\le2\), continuity gives
\(\Phi_b\le\Phi_a\le C_q\Phi_b^{1/q}\) for all \(0<r<1\).
By \eqref{eq:contact-convert},
\[
 H(a)\le H(b)\le (b/a)H(a).
\]
The intermediate value theorem now gives every finite upper limit
in the statement.

For \(H=\infty\) use \(a=1\) and replace the coefficient \(u_j\)
in \(B\) by \(u_j^2\), keeping the argument \(u/u_j\).
The first sequence still gives \(\kappa_-\) since
\(u_{j-1}^2=o(u_j)\). The second gives divergence to infinity.
Finally, \(h(s)\) is continuous and positive for small \(s>0\).
Between the lower and upper limits every intermediate value of
\(k(s)\) therefore occurs arbitrarily close to zero.
\end{proof}

\subsection{A finite approximation with vanishing relative error}
For irregular quantiles the two bounds in \eqref{eq:contact-quantiles}
can differ by an unbounded factor. One can still recover an asymptotic
equivalent from finite sums. The point of the lower bound is to choose
the size of the finite problem before computing the time constant.

\begin{theorem}\label{thm:contact-finite}
Put \(r=\sqrt2\,s\), \(n=\mathcal N(r)\), and
\[
 D=\frac{\min\{1,Q(1/n)\}}{n},\qquad K=\lceil D^{-3}\rceil,\qquad
 j=\lfloor Kr+1/2\rfloor,\qquad y=(K+j,K-j).
\]
In the lattice \(\ell^1\) ball of radius \(K^2\) centered at zero,
cap the times at \(K^2\) and round them up to multiples of \(1/K\).
Write \(\widetilde T\) for passage time restricted to the ball with
these times. Then
\begin{equation}\label{eq:contact-equivalent}
 h(s)\sim\frac{1}{2\sqrt2}
 \left(\frac{\E\widetilde T(0,y)}{K}-2\right)
 \qquad(s\downarrow0).
\end{equation}
\end{theorem}

\begin{proof}
Before rounding, denote the capped, restricted time by \(\widehat T\).
It agrees with \(T=T(0,y)\) whenever either is below \(K^2\).
Indeed, a path of smaller cost stays in the ball and uses no capped
bond. Both are bounded by the lesser \(Z\) of the original costs of
the two paths along opposite sides of the rectangle with corners
\(0,y\). For small \(s\) these paths are bond-disjoint and each has
\(2K\) bonds. Thus \(\E Z^2\le (2K\E\tau_e)^2\) by bounding the square
of the minimum by the product. It follows that
\[
 \E|T-\widehat T|\le\E[Z\mathbf1_{\{Z\ge K^2\}}]\le C .
\]
Rounding adds at most \(\widehat T/K\), since every bond costs at
least one. By
\href{https://arxiv.org/pdf/1406.3105\#page=2}{Damron and Kubota,
Proposition~1.1}~\cite{DK} under
\hyperlink{contact-dk}{assumptions (A1) and (A2)},
\(0\le\E T-\mu(y)\le C\sqrt{K\log K}\).
The Lipschitz bound on \(\Phi\) absorbs the rounding of \(Kr\), so
\[
 \left|\frac{\E\widetilde T(0,y)}K-2-\Phi(r)\right|
 \le C\sqrt{\frac{\log K}{K}}=o(D).
\]
Since \(\Phi(r)\ge cD\), \eqref{eq:contact-convert} proves the claim.
\end{proof}

For each input \(s\), the expectation in \eqref{eq:contact-equivalent}
is a finite polynomial in the probabilities of the rounded times.
One may sum over all assignments to the bonds in the ball.
The calculation assumes the critical probability and the required
quantiles and bin probabilities as inputs. Its size can grow very
quickly even for a bounded law.

\paragraph{The exponent for two edge times.}
Does the logarithmic contact exponent exist when each edge
takes time one or two? Corollary~\ref{cor:contact-exponents}
reduces the question to convergence of \(\log v_n/\log n\).
Theorem~\ref{thm:contact-range} separates two possible causes
of oscillation. For two edge times, any oscillation must come
from the critical oriented bonds. For a law with support
accumulating at one, the excess costs alone can force oscillation
even if the variance exponent exists.

\section*{Acknowledgments}
\addcontentsline{toc}{section}{Acknowledgments}
Generous AI assisted. The author is responsible for the paper's content.


\clearpage
\begin{thebibliography}{99}
\addcontentsline{toc}{section}{References}
\setlength{\itemsep}{4pt}


\bibitem{AD}
A.~Auffinger and M.~Damron,
\emph{Differentiability at the edge of the percolation cone and related
results in first-passage percolation},
Probab. Theory Related Fields 156 (2013), 193--227.
\href{https://doi.org/10.1007/s00440-012-0425-4}{doi:10.1007/s00440-012-0425-4}.
\href{https://arxiv.org/abs/1105.4172}{arXiv:1105.4172}.


\bibitem{BK}
J.~van den Berg and H.~Kesten,
\emph{Inequalities with applications to percolation and reliability},
J. Appl. Probab. 22 (1985), 556--569.
\href{https://doi.org/10.2307/3213860}{doi:10.2307/3213860}.

\bibitem{vdBK}
J.~van den Berg and H.~Kesten,
\emph{Inequalities for the time constant in first-passage percolation},
Ann. Appl. Probab. 3 (1993), 56--80.
\href{https://ir.cwi.nl/pub/1540/1540D.pdf\#page=4}{Definition~(2.8)}.

\bibitem{DCTT}
H.~Duminil-Copin, V.~Tassion, and A.~Teixeira,
\emph{The box-crossing property for critical two-dimensional oriented
percolation}, Probab. Theory Related Fields 171 (2018), 685--708.
\href{https://doi.org/10.1007/s00440-017-0790-0}{doi:10.1007/s00440-017-0790-0}.
All locators refer to \href{https://arxiv.org/abs/1610.10018v1}{arXiv:1610.10018v1}.

\bibitem{DK}
M.~Damron and N.~Kubota,
\emph{Rate of convergence in first-passage percolation under low moments},
Stochastic Process. Appl. 126 (2016), 3065--3076.
\href{https://doi.org/10.1016/j.spa.2016.04.001}{doi:10.1016/j.spa.2016.04.001}.
\href{https://arxiv.org/abs/1406.3105v3}{arXiv:1406.3105v3}.


\bibitem{DL}
R.~Durrett and T.~M.~Liggett,
\emph{The shape of the limit set in Richardson's growth model},
Ann. Probab. 9 (1981), 186--193.
\href{https://doi.org/10.1214/aop/1176994460}{doi:10.1214/aop/1176994460}.


\bibitem{Harris}
T.~E.~Harris,
\emph{A lower bound for the critical probability in a certain percolation
process}, Proc. Cambridge Philos. Soc. 56 (1960), 13--20.
\href{https://doi.org/10.1017/S0305004100034241}{doi:10.1017/S0305004100034241}.

\bibitem{Henriksson}
A.~Henriksson,
\href{https://zenodo.org/records/24965370/files/Flat_Edges_in_Planar_First_Passage_Percolation_v1.pdf}{%
\emph{Flat edges in planar first-passage percolation}},
draft of 8 December 2026, Theorem~1.

\bibitem{Li}
W.~Li and ChatGPT,
\href{https://github.com/VictorLiwentao/proofatlas-research-notes/blob/470946cee7a9cc968f03a8a13620734c734a8cea/problems/439/flat-faces.tex\#L45-L55}{%
\emph{Flat faces and corners in planar first-passage percolation}},
draft of 11 December 2026, Theorem~1.1.

\bibitem{Marchand}
R.~Marchand,
\emph{Strict inequalities for the time constant in first passage percolation},
Ann. Appl. Probab. 12 (2002), 1001--1038.
\href{https://doi.org/10.1214/aoap/1031863179}{doi:10.1214/aoap/1031863179}.


\bibitem{Planar}
\emph{Fluctuations and curvature in planar first-passage percolation},
unrefereed draft,
\href{https://hexagonmath.org/2612.02098v1}{Hexagon 2612.02098v1},
14 December 2026. We use commit 963cdb40 of the
\href{https://github.com/scottnarmstrong/FPP-fluctuations/tree/963cdb40fa18cdf38e3c0b30d5dfa6d30d15770d}{FPP-fluctuations repository}.
\href{https://github.com/scottnarmstrong/FPP-fluctuations/blob/963cdb40fa18cdf38e3c0b30d5dfa6d30d15770d/paper/planar/planar.tex\#L116-L143}{Hypotheses and Theorem~A}.


\bibitem{SS}
O.~Schramm and J.~E.~Steif,
\emph{Quantitative noise sensitivity and exceptional times for percolation},
\href{https://annals.math.princeton.edu/2010/171-2/p01}{Ann. of Math.
(2) 171 (2010), 619--672}.
\href{https://arxiv.org/abs/math/0504586}{arXiv:math/0504586}.

\bibitem{WuPeng}
P.~Wu and Q.~Peng,
\href{https://doi.org/10.5281/zenodo.25653380}{\emph{Flat edges, facets and
supporting planes in periodic first-passage percolation}},
version 2.0.0, 26 December 2026, Theorem~B.
\end{thebibliography}
\end{document}